\documentclass[final,3p,times]{elsarticle}

\usepackage{amssymb}
\usepackage{graphicx,setspace}
\usepackage{psfrag}
\usepackage{amsfonts}
\expandafter\let\csname equation*\endcsname\relax
\expandafter\let\csname endequation*\endcsname\relax
\usepackage{amsmath}
\usepackage{amssymb, amsthm}
\usepackage{mathrsfs}
\usepackage{epstopdf}
\usepackage{float}
\usepackage{lineno,hyperref}
\usepackage{color}
\usepackage{subfigure}
\usepackage{xcolor}

\usepackage{amsmath}
\usepackage{dsfont} 
\usepackage{amssymb} 
\usepackage{graphicx,color}
\usepackage{extarrows}

\usepackage[table]{xcolor}
\usepackage{array}
\usepackage{tabularx}

\usepackage{graphicx}

\usepackage{epstopdf}

\journal{arXiv}

\begin{document}
\newtheorem{definition}{Definition}[section]
\newtheorem{lemma}{Lemma}[section]
\newtheorem{remark}{Remark}[section]
\newtheorem{theorem}{Theorem}[section]
\newtheorem{proposition}{Proposition}
\newtheorem{assumption}{Assumption}
\newtheorem{example}{Example}
\newtheorem{corollary}{Corollary}[section]
\def\ep{\varepsilon}
\def\Rn{\mathbb{R}^{n}}
\def\Rm{\mathbb{R}^{m}}
\def\E{\mathbb{E}}
\def\hte{\hat\theta}
\renewcommand{\theequation}{\thesection.\arabic{equation}}
\begin{frontmatter}



\title{Bifurcations and noise-induced tipping in a stochastic Stommel two-box model}


  \author{Ruobing Han\fnref{addr1,addr2}}\ead{262221003@stu.gbu.edu.cn}
  \author{Shenglan Yuan\corref{cor1}\fnref{addr1}}
  \ead{shenglanyuan@gbu.edu.cn}\cortext[cor1]{Corresponding author}

  \address[addr1]{\rm Department of Mathematics, School of Sciences, Great Bay University, Dongguan 523000, China }
  \address[addr2]{\rm Department of Mathematics, College of Science, Southern University of Science and Technology,  Shenzhen 518055,
   China}

\begin{abstract}
Environmental fluctuations trigger transitions between coexisting circulation states and affect the persistence of the Atlantic Meridional Overturning Circulation. This work examines noise-induced tipping and the associated finite-time probability evolution in a two-dimensional Stommel model driven by Gaussian noise and symmetric $\alpha$-stable L\'evy noise. The deterministic analysis identifies a bistable interval bounded by a nonsmooth bifurcation at its lower end and a smooth saddle-node bifurcation at which the forward circulation equilibrium disappears. Within this interval, a nonlocal Fokker--Planck equation describes the evolution of the joint density under deterministic drift, Gaussian diffusion, and L\'evy jumps. Monte Carlo simulations estimate the joint temperature--salinity density, circulation-strength density, and basin occupancy probabilities. Sample trajectories complement these statistics by illustrating basin crossings and subsequent adjustment toward competing circulation states. The results indicate that probability redistribution between basins persists even after the dominant density peak evolves more slowly. Different initial distributions produce distinct occupancy histories, with differences remaining at the end of the simulated interval. Stronger freshwater forcing weakens the ON equilibrium circulation and shifts probability toward the model's reverse circulation state. For distributions initialized near their respective ON equilibria, increasing the freshwater forcing parameter from $1.1$ to $1.2$ raises the OFF occupancy probability from approximately $3.66\%$ to $58.8\%$ at dimensionless time $t=50$. Within specified ranges we choose, decreasing the L\'evy stability index or increasing its amplitude coefficient broadens the joint density and reduces local concentration near ON equilibrium when other parameters are fixed. Moreover, the ensemble statistics and sample trajectories connect noise-induced tipping to basin crossings followed by adjustment toward the OFF state, while the corresponding deterministic ON equilibrium remains locally stable. These findings highlight the importance of background freshwater forcing and tail behavior of the perturbation amplitude in assessing circulation persistence and tipping risk.
\end{abstract}


\end{frontmatter}


\section{Introduction}
Changes in the strength of the Atlantic Meridional Overturning Circulation (AMOC) influence the ocean temperatures and precipitation, and further alter the regional climate and ecosystems. Ciemer et al.~\cite{CWKB} examined how AMOC weakening affected southern Amazon rainfall and rainforest stability through changes in tropical Atlantic sea surface temperatures. These climatic and ecological implications motivate investigation of AMOC stability and state transitions. The underlying thermohaline dynamics involve nonlinear feedbacks among temperature, salinity, and circulation. Stommel's two-box model illustrated that thermally and salinity-driven stable circulation states coexist under the same external forcing~\cite{Stommel1961}. This model proposes a basic framework for studying thermohaline multistability and transitions between circulation states.

Thermohaline circulation exhibits nonlinear responses to freshwater forcing, including multiple equilibria, hysteresis, and abrupt state transitions~\cite{Rahmstorf1996,Rahmstorf2005,vanWesten2024}. These responses can be interpreted through dynamical systems theory by investigating how equilibria and their stability change as freshwater forcing varies~\cite{HAD}. In low-dimensional thermohaline models, this analysis extends to the geometry of basins of attraction, linking the coexistence of stable circulation states to their dependence on initial conditions.

In addition to deterministic feedbacks, ocean dynamics are influenced by irregular atmospheric forcing. When atmospheric fluctuations occur on timescales much shorter than the oceanic response, their effects can be represented as stochastic forcing on slowly evolving variables~\cite{Hasselmann1976}. This framework explains how the ocean's integrated response for short-timescale atmospheric forcing generates low-frequency sea surface temperature variability~\cite{FrankignoulHasselmann1977}. In systems with multiple attractors, stochastic perturbations cause fluctuations near equilibria and drive trajectories out of their original basins of attraction. Under quasistatic changes in freshwater forcing, the loss of an attracting circulation state at a bifurcation triggers a transition to another state. Noise-induced tipping occurs within the bistable regime, where a stochastic perturbation displaces a trajectory across the basin boundary and the trajectory subsequently evolves toward the other circulation state~\cite{Cessi1994,Ashwin2012}. Thus, understanding stochastic circulation dynamics requires consideration of the deterministic phase-space structure and the statistical properties of perturbations.

Previous studies investigated predictability and metastable persistence in thermohaline circulation models. Lohmann and Schneider~\cite{LohmannSchneider1999} used phase-space analysis and evolving probability distributions to examine initial uncertainty and predictability in the Stommel model. Berglund and Gentz~\cite{BerglundGentz2002} utilized sample-path analysis to characterize metastable residence in slowly driven stochastic climate models, with applications including hysteresis in a thermohaline circulation box model.

Recent studies applied rare event sampling and large deviation theory to investigating the probabilities and pathways of noise-induced AMOC transitions. By using trajectory-adaptive multilevel sampling, Castellana et al.~\cite{Castellana2019} estimated transition probabilities within a specified time horizon in a stochastic five-box model. They also distinguished different types of circulation weakening and collapse. Soons et al.~\cite{Soons2024} computed the most probable transition paths for AMOC collapse and recovery based on large deviation theory. They examined the physical processes through which stochastic freshwater forcing triggered transitions, as well as differences between collapse and recovery pathways. These studies deepen understanding of stochastic AMOC transitions through event probabilities and path structure, providing a foundation for studying how probability distributions of trajectory ensembles evolve.

The statistical structure of stochastic forcing also influences transitions between dynamical states. Gaussian forcing represents continuous fluctuations, whereas non-Gaussian $\alpha$-stable L\'evy forcing introduces jumps with heavy-tailed increments. Ditlevsen's analysis of ice-core records identified a fast noise component consistent with an $\alpha$-stable distribution, motivating consideration of extreme perturbations in abrupt paleoclimate changes~\cite{Ditlevsen1999a}. His study of a double-well system further displayed how individual extreme events could contribute to transitions between metastable states~\cite{Ditlevsen1999b}. Imkeller and Pavlyukevich~\cite{ImkellerPavlyukevich2006} derived small-noise first-exit asymptotics for systems driven by Brownian motion and a symmetric $\alpha$-stable L\'evy component. In the Ghil--Sellers energy balance model, Lucarini et al.~\cite{Lucarini2022} found different residence-time scaling laws and transition paths under Gaussian and L\'evy forcing. Yuan et al.~\cite{YLZ} combined deterministic stability analysis, Monte Carlo simulations, and nonlocal Fokker--Planck methods to investigate stochastic bifurcations and tipping in insect outbreak models. These related studies motivate examining how continuous fluctuations and heavy-tailed jumps shape probability distributions and state transitions in conceptual climate models.

Earlier studies of L\'evy-driven thermohaline model focused on exit-time statistics and the evolution of the most likely states. Wang et al.~\cite{Wang2012} numerically solved a nonlocal mean exit time equation and showed that the persistence of salinity differences within prescribed ranges depended on the stability index $\alpha$. Tesfay et al.~\cite{Tesfay2020} considered a one-dimensional salinity model obtained under a fast thermal relaxation approximation. They tracked the maxima of time-dependent probability densities governed by a nonlocal Fokker--Planck equation to characterize changes in the most likely circulation state. Their results presented that within certain ranges of $\alpha$, even weak L\'evy forcing could shift the most likely state toward weaker circulation.

In this work, we examine how stochastic perturbations redistribute probability between the ON and OFF basins when the equilibria become metastable states. We also follow the dynamical trajectories to determine how a temporary weakening of forward circulation develops into a recovery toward ON or a transition toward OFF. The joint probability density $p(\hat{t},\hat{s},t)$ describes the distribution of trajectory ensembles in temperature--salinity phase space. The probability density of circulation strength $\hat{\Psi}=\hat{T}-\hat{S}$ characterizes the relative likelihood of different circulation strengths. Basin occupancy probabilities quantify the probability that the system lies within each basin of attraction at a given time.

To this end, the Stommel two-box model retains both the temperature difference $\hat{T}$ and the salinity difference $\hat{S}$ as dynamical variables incorporating Gaussian noise and symmetric $\alpha$-stable L\'evy noise. In the bistable regime considered here, the ON and OFF equilibria represent temperature-dominated forward circulation and salinity-dominated reverse circulation, respectively. Analysis of the deterministic system identifies the equilibria, their local stability, and the boundary between their basins of attraction. The corresponding nonlocal Fokker--Planck equation describes how drift, local diffusion, and jumps shape the joint density of $\hat{T}$ and $\hat{S}$. Monte Carlo simulations estimate the joint density of $(\hat{T},\hat{S})$, the density of circulation strength $\hat{\Psi}=\hat{T}-\hat{S}$, and the probability of occupying each basin at a given time. The baseline experiment starts from a distribution centered near the ON equilibrium. Further experiments vary the center of the initial distribution, the freshwater forcing, the L\'evy stability index $\alpha_i$, and the noise amplitude $\sigma_i$ in turn. Basin occupancy probabilities indicate whether probability mass continues to shift between basins as the shape of the dominant density peak changes more slowly. We further investigate noise-induced tipping by analyzing sample trajectories in the $(\hat{T},\hat{S})$ plane and the corresponding time series of $\hat{\Psi}$. We examine how freshwater forcing influences the circulation response to the same stochastic perturbations, and how the L\'evy stability index $\alpha_i$ and noise amplitude $\sigma_i$ affect excursions from the ON equilibrium ($i=1,2$). Basin crossings and subsequent residence near the OFF equilibrium help distinguish noise-induced tipping from temporary circulation reversals.

The remainder of the manuscript is organized as follows. Section~\ref{sec:deterministic-model} introduces the deterministic Stommel model and its phase-space structure. Section~\ref{sec:stochastic-model} formulates the stochastic model with Gaussian and L\'evy perturbations, and derives the corresponding Fokker--Planck equation. Section~\ref{sec:numerical-results} presents the numerical methods and comparative simulation results. Section~\ref{sec:conclusions} summarizes the main findings and concolusions, as well as a number of directions for future study.

\section{Bifurcations and Basins of Attraction}\label{sec:deterministic-model}

We first examine how freshwater forcing weakens the forward circulation, and identify the threshold at which the stable ON equilibrium disappears. Within the bistable regime, we then determine the boundary between the ON and OFF basins of attraction. This boundary provides a reference for tracing noise-induced transitions between the two circulation states.

\begin{figure}[!t]
    \centering
    \includegraphics[width=0.95\linewidth]{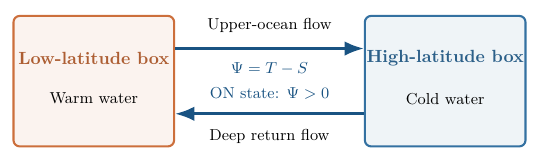}
    \caption{Schematic of the Stommel two-box model~\eqref{eq:amoc-nonoise}.}
    \label{fig:stommel-two-box}
\end{figure}

The deterministic Stommel two-box model is written in the following nondimensional form~\cite{AAJQW}:

\begin{equation}
\label{eq:amoc-nonoise}
\left\{
\begin{aligned}
\dot T &= f_1(T,S),\\
\dot S &= f_2(T,S),
\end{aligned}
\right.
\end{equation}
where 
\begin{align}
f_1(T,S) &= \eta_1-T(1+|T-S|), \label{eq:2.2}\\
f_2(T,S) &= \eta_2-S(\eta_3+|T-S|). \label{eq:2.3}
\end{align}
Here \(T\) and \(S\) represent the dimensionless temperature and salinity contrasts between the low-latitude and high-latitude boxes. In the high-latitude North Atlantic, surface waters cool and become denser as they lose heat to the atmosphere, promoting deep-water formation. Freshwater input counteracts this increase in density by lowering the salinity of surface waters. The two-box model represents these processes through the opposing contributions of temperature and salinity to the density difference between the boxes. After nondimensionalization, the circulation strength is given by \(\Psi=T-S\), which expresses the net effect of the temperature and salinity differences in driving the flow. When \(T>S\), the thermal contribution dominates and the model exhibits forward circulation. When \(S>T\), the salinity contribution dominates and the model exhibits reverse circulation. The parameters \(\eta_1\) and \(\eta_2\) characterize the relative strengths of thermal and freshwater forcing, respectively, while \(\eta_3\) denotes the ratio of the thermal to freshwater surface restoring time scales. The Stommel two-box model is illustrated in Figure~\ref{fig:stommel-two-box}.

\begin{figure}[!t]
    \centering
    \includegraphics[width=\linewidth]{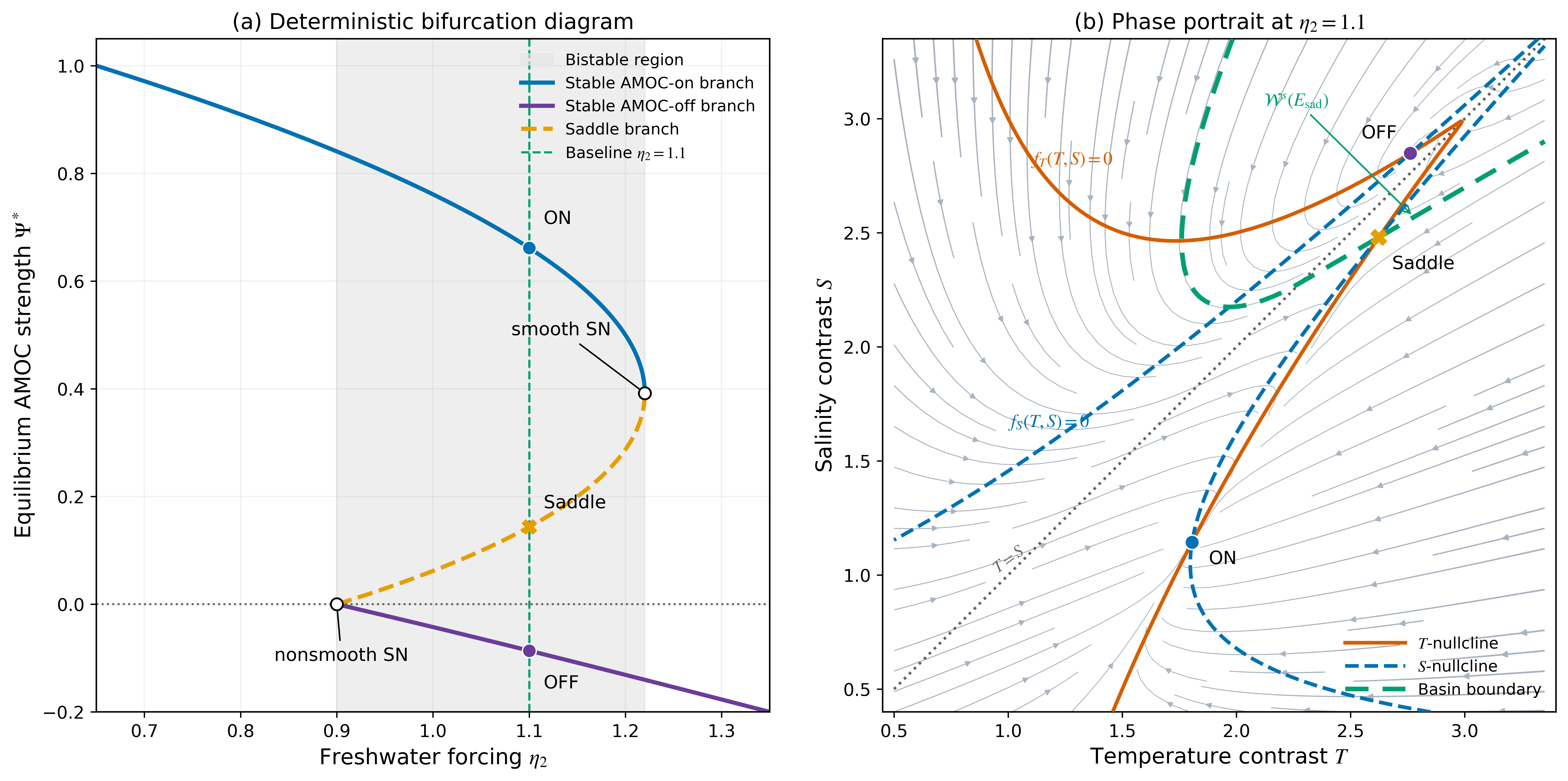}
    \caption{Bifurcation structure and phase portrait of the Stommel two-box model
    ~\eqref{eq:amoc-nonoise} with $\eta_1=3$ and $\eta_3=0.3$. (a) Equilibrium circulation strength $\Psi^*=T^*-S^*$ as freshwater forcing $\eta_2$ varies. (b) Phase portrait at $\eta_2=1.1$, displaying the equilibria, temperature and salinity nullclines, and deterministic flow.}
    \label{fig:deterministic-structure}
\end{figure}

At equilibrium, the temperature and salinity differences satisfy $\dfrac{dT}{dt}=\dfrac{dS}{dt}=0$. Let $\Psi^{*}=T^{*}-S^{*}$ denote the equilibrium circulation strength, where $T^{*}$ and $S^{*}$ are the steady-state values of $T$ and $S$. The equilibrium conditions then give
\[
T^{*}=\frac{\eta_1}{1+|\Psi^{*}|},\qquad
S^{*}=\frac{\eta_1}{1+|\Psi^{*}|}-\Psi^{*}.
\]
To sustain a given equilibrium circulation strength $\Psi^{*}$, the
freshwater forcing $\eta_2$ satisfies
\[
\eta_2 =(\eta_3+|\Psi^{*}|)
\left(\frac{\eta_1}{1+|\Psi^{*}|}-\Psi^{*} \right).
\]

With \(\eta_1=3\) and \(\eta_3=0.3\) fixed, \(\eta_2\) is varied to obtain the bifurcation diagram of the equilibria shown in \hyperref[fig:deterministic-structure]{Fig.~\ref*{fig:deterministic-structure}(a)}. The solid blue line denotes the stable AMOC-ON branch, which corresponds to temperature-dominated forward circulation ($\Psi^{*}>0$). The solid purple line stands for the stable AMOC-OFF branch, which corresponds to salinity-dominated reverse circulation ($\Psi^{*}<0$). The dashed yellow line denotes the unstable branch of saddle points. Here, OFF represents a state of reversed exchange between the two boxes and does not imply that all currents in the Atlantic Ocean cease.

The choice of the model's initial state is motivated by observations of the present-day AMOC. From April 2004 to November 2024, the RAPID--MOCHA--WBTS array monitored transport across the Atlantic at $26.5^\circ\mathrm{N}$. Over this period, the circulation featured net northward transport in the upper ocean and a southward return flow of North Atlantic Deep Water. The monthly AMOC transport had a mean of $17.1\ \mathrm{Sv}$ and a temporal standard deviation of $3.2\ \mathrm{Sv}$ ($1\ \mathrm{Sv}=10^6\ \mathrm{m^3\,s^{-1}}$)~\cite{RAPIDIntegratedTransports}. The observed overturning circulation is qualitatively consistent with the ON state ($\Psi>0$) of the two-box model~\eqref{eq:amoc-nonoise}. Motivated by this correspondence, the deterministic bifurcation analysis is initiated in the regime \(\eta_2<0.9\), where the ON state is the unique stable equilibrium for \(\eta_1=3\) and \(\eta_3=0.3\). The ON equilibrium branch is then traced as the freshwater forcing parameter \(\eta_2\) increases, allowing us to investigate the emergence of bistability and the subsequent disappearance of the ON state.

For $\eta_2<0.9$, the stable ON state is the unique equilibrium, and its circulation strength $\Psi_{\mathrm{on}}^*$ decreases as freshwater forcing increases. Since $S$ is defined as low-latitude salinity minus high-latitude salinity, stronger freshwater input at high latitudes increases $S$. This freshening lowers the density of high-latitude water and offsets the effect of high-latitude cooling, thereby weakening the temperature-dominated forward circulation.

At the lower critical value $\eta_{2,\mathrm{NS}}=0.9$, the stable ON equilibrium persists, and an additional equilibrium appears at $T^*=S^*=3$ on the switching line $T=S$, where $\Psi^*=0$. At this equilibrium, the thermal and haline contributions to the density difference between the two boxes cancel exactly.
Because the absolute value term has different one-sided derivatives across the switching line, the left- and right-hand slopes of the equilibrium branch at $\Psi^*=0$ are
\[
\left.\frac{\mathrm d\eta_2}{\mathrm d\Psi^*}\right|_{0^-}=-2.4,
\qquad
\left.\frac{\mathrm d\eta_2}{\mathrm d\Psi^*}\right|_{0^+}=1.8,
\]
respectively. The change in slope from negative to positive identifies a nonsmooth local minimum of \(\eta_2\) at \(\Psi^*=0\). As \(\eta_2\) increases beyond \(0.9\), a stable OFF equilibrium and a saddle point emerge from the switching line \(T=S\), while the stable ON equilibrium persists. This transition corresponds to a nonsmooth saddle-node bifurcation.

The gray shading in Fig.~\ref{fig:deterministic-structure}(a) marks the bistable interval $\eta_{2,\mathrm{NS}}<\eta_2<\eta_{2,\mathrm{SN}}$, where $\eta_{2,\mathrm{SN}}\approx1.220115$. Within this interval, stable ON and OFF equilibria coexist with a saddle point. As $\eta_2$ rises, the OFF and saddle branches separate, while $\Psi^*$ decreases along the ON branch and increases along the saddle branch. The ON and saddle branches therefore converge as the forcing approaches the upper critical value.

As $\eta_2$ grows to the upper critical value, the stable ON equilibrium and the saddle point coalesce in the smooth region $T>S$. At this point,
\[
\frac{\mathrm d\eta_2}{\mathrm d\Psi^*} =\frac{2.1}{(1+\Psi^*)^2}-0.3-2\Psi^*=0, \qquad \eta_{2,\mathrm{SN}}\approx1.220115,\quad \Psi_{\mathrm{SN}}^*\approx0.391938.
\]
Since $\Psi_{\mathrm{SN}}^*>0$, the ON branch terminates at a finite positive circulation strength. Beyond the upper threshold, the ON equilibrium and the saddle point disappear, leaving only the stable OFF equilibrium. As freshwater forcing increases quasistatically, the system~\eqref{eq:amoc-nonoise} follows the stable ON branch until it terminates at $\eta_{2,\mathrm{SN}}\approx1.220115$. This saddle-node bifurcation marks the threshold for tipping from ON to OFF. When freshwater forcing subsequently decreases quasistatically, the system~\eqref{eq:amoc-nonoise} follows the stable OFF branch down to $\eta_{2,\mathrm{NS}}=0.9$, where this branch terminates. The different thresholds for the forward and return transitions give rise to the hysteresis shown in Fig.~\ref{fig:deterministic-structure}(a).

Fig.~\ref{fig:deterministic-structure}(b) demonstrates the phase plane at
$\eta_2=1.1$, a value within the bistable regime marked by the vertical
dashed green line as in Fig.~\ref{fig:deterministic-structure}(a).
The solid orange curve $f_1(T,S)=0$ and the dashed blue curve
$f_2(T,S)=0$ are the temperature and salinity nullclines, respectively.
Their three intersections correspond to the ON equilibrium, the OFF
equilibrium, and the saddle point. 

At \(\eta_2=1.1\), linearization about the ON equilibrium yields two negative real eigenvalues, approximately \(-2.767\) and \(-0.518\), identifying it as a stable node. At the OFF equilibrium, the eigenvalues form a complex conjugate pair, approximately \(-0.779\pm1.356\,\mathrm{i}\), identifying it as a stable focus. After a small perturbation, trajectories approach the ON equilibrium without spiraling, whereas they spiral toward the OFF equilibrium with progressively smaller oscillations. The saddle point has one negative and one positive eigenvalue, approximately \(-2.249\) and \(0.518\), corresponding to its stable and unstable directions.

The gray arrows indicate the direction of deterministic motion in the \((T,S)\) plane. The dotted gray line \(T=S\) marks the switching line, where the instantaneous circulation strength vanishes. The dashed green curve is the stable manifold \(\mathcal W^s(E_{\mathrm{sad}})\) of the saddle point and forms the boundary between the ON and OFF basins of attraction. Trajectories starting on the stable manifold converge to the saddle point in forward time, whereas trajectories starting in the two basins of attraction converge to their respective stable equilibria.

With the fixed freshwater forcing within the bistable regime, any deterministic trajectory that starts in either basin of attraction remains in that basin. Thus, at the same forcing level, the system~\eqref{eq:amoc-nonoise} sustains either forward or reverse exchange, depending on which basin of attraction contains the initial state.

\section{Stochastic Dynamics of the AMOC Two-Box Model}\label{sec:stochastic-model}

Can environmental perturbations drive transitions between the ON equilibrium and OFF equilibrium states while both equilibria remain locally metastable? To address this question, this section introduces Gaussian and L\'evy perturbations into the two-box model~\eqref{eq:amoc-nonoise} to test whether they trigger a transition between ON equilibrium and OFF equilibrium.

We extend the deterministic model~\eqref{eq:amoc-nonoise} by introducing independent Gaussian
and symmetric $\alpha$-stable jump perturbations into the temperature and salinity equations. This formulation includes continuous fluctuations and intermittent jumps.

The resulting dimensionless stochastic differential equations are
\begin{equation}
\label{eq:mixed-amoc}
\left\{
\begin{aligned}
d\hat{T}
&=
f_1(\hat{T},\hat{S})\,dt
+\sqrt{d_1}\,dW_t^1
+\sigma_1\,dL_t^{\alpha_1},
\\
d\hat{S}
&=
f_2(\hat{T},\hat{S})\,dt
+\sqrt{d_2}\,dW_t^2
+\sigma_2\,dL_t^{\alpha_2},
\end{aligned}
\right.
\end{equation}
where the drift functions $f_1$ and $f_2$ are the same as those
defined in Eqs.~\eqref{eq:2.2}--\eqref{eq:2.3}.

The processes $W^1$ and $W^2$ are independent standard Brownian motions satisfying 
\begin{equation}
\label{eq:brownian-normalization}
W_{t+h}^i-W_t^i\sim\mathcal{N}(0,h),
\qquad h>0,\quad i=1,2.
\end{equation}
Consequently, the variance per unit time of the Gaussian forcing in coordinate $i$ is:
\begin{equation}
\label{eq:gaussian-variance}
\operatorname{Var}
\left[
\sqrt{d_i}\left(W_{t+h}^i-W_t^i\right)
\right]
=d_i h,  \quad d_i\geq 0.
\end{equation}
The Gaussian terms represent continuous stochastic perturbations
to the temperature and salinity contrasts.

The processes $L^{\alpha_1}$ and $L^{\alpha_2}$ are independent
standard symmetric $\alpha$-stable L\'evy processes with
$0<\alpha_i<2$. They are also independent of $W_i$.
Their characteristic functions are specified by
\begin{equation}
\label{eq:stable-normalization}
\mathbb{E}
\left[
\exp\left(
\mathrm{i}u
\left(L_{t+h}^{\alpha_i}-L_t^{\alpha_i}\right)
\right)
\right]
=
\exp\left(-h|u|^{\alpha_i}\right).
\end{equation}
Each stable process $L^{\alpha_i}$ has L\'evy triplet
$(0,0,\nu_{\alpha_i})$.
Its L\'evy measure is
\begin{equation}
\label{eq:stable-levy-measure}
\nu_{\alpha_i}(dy)
=
c_{\alpha_i}|y|^{-1-\alpha_i}\,dy,
\qquad y\neq0,
\end{equation}
where
\begin{equation}
\label{eq:stable-normalization-constant}
c_{\alpha_i}
=
\frac{
\alpha_i
\Gamma\left(\frac{1+\alpha_i}{2}\right)
}{
2^{1-\alpha_i}\sqrt{\pi}
\Gamma\left(1-\frac{\alpha_i}{2}\right)
}.
\end{equation}
The parameters $\sigma_i\geq0$ control the jump amplitudes, while
$\alpha_i$ controls the tail exponent of the stable increments.
The jump terms provide a representation of intermittent perturbations including occasional large changes.

The Gaussian and L\'evy jump contributions are combined into
\begin{equation}
\label{eq:combined-noise}
Z_t^i=\sqrt{d_i}\,W_t^i+\sigma_i L_t^{\alpha_i}.
\end{equation}
Independence gives the increment characteristic function
\begin{equation}
\label{eq:combined-characteristic-function}
\mathbb{E}
\left[
e^{\mathrm{i}u(Z_{t+h}^i-Z_t^i)}
\right]
=
\exp\left[
-h\left(
\frac{d_i}{2}u^2
+\sigma_i^{\alpha_i}|u|^{\alpha_i}
\right)
\right].
\end{equation}
Thus, the two noise parameters have distinct roles: $d_i$ controls the continuous Gaussian contribution, whereas $\sigma_i$ and $\alpha_i$ control the stable jump contribution. Setting $d_i=0$ recovers purely stable jump forcing in that coordinate; setting $\sigma_i=0$ gives purely Gaussian forcing. The deterministic model~\eqref{eq:amoc-nonoise} is recovered when all noise intensities vanish.

Let $x=(\hat{t},\hat{s})$, with coordinate unit vectors $e_1=(1,0)$ and $e_2=(0,1)$. For a smooth and compactly supported test function $\varphi$, applying It\^o's formula for jump processes to Eq.~\eqref{eq:mixed-amoc} yields the infinitesimal generator
\begin{equation}
\label{eq:mixed-generator}
\begin{aligned}
\mathcal{A}\varphi(x)
={}&
f_1\partial_{\hat{t}}\varphi
+f_2\partial_{\hat{s}}\varphi
+\frac{d_1}{2}\partial_{\hat{t}\hat{t}}\varphi
+\frac{d_2}{2}\partial_{\hat{s}\hat{s}}\varphi
\\
&+
\sigma_1^{\alpha_1}c_{\alpha_1}
\int_{\mathbb{R}\setminus\{0\}}
\frac{
\varphi(x+ye_1)-\varphi(x)
-y\,e_1\cdot\nabla\varphi(x)
\mathbf{1}_{\{|y|<1\}}
}{
|y|^{1+\alpha_1}
}\,dy
\\
&+
\sigma_2^{\alpha_2}c_{\alpha_2}
\int_{\mathbb{R}\setminus\{0\}}
\frac{
\varphi(x+ye_2)-\varphi(x)
-y\,e_2\cdot\nabla\varphi(x)
\mathbf{1}_{\{|y|<1\}}
}{
|y|^{1+\alpha_2}
}\,dy.
\end{aligned}
\end{equation}
The factors $\sigma_i^{\alpha_i}$ follow from the scaling property of the stable L\'evy measures. In particular, scaling a jump by $\sigma_i>0$ transforms the corresponding Lévy measure in Eq.~\eqref{eq:stable-levy-measure} into
\begin{equation*}
\label{eq:scaled-levy-measure}
c_{\alpha_i}
\left|\frac{y}{\sigma_i}\right|^{-1-\alpha_i}
\frac{dy}{\sigma_i}
=
\sigma_i^{\alpha_i}
c_{\alpha_i}|y|^{-1-\alpha_i}\,dy.
\end{equation*}

Let $p(\hat{t},\hat{s},t)$ denote the joint probability density of $(\hat{T},\hat{S})$. The density $p$ satisfies 
\begin{equation}
\label{eq:weak-density-evolution}
\frac{d}{dt}
\int_{\mathbb{R}^2}\varphi(x)p(x,t)\,dx
=
\int_{\mathbb{R}^2}
(\mathcal{A}\varphi)(x)p(x,t)\,dx.
\end{equation}
Applying integration by parts formula to the right-hand side of
Eq.~\eqref{eq:weak-density-evolution} transfers the derivatives from the test function $\varphi$ to the density $p$. It gives the forward equation
$\partial_t p=\mathcal{A}^{*}p$, where $\mathcal{A}^{*}$ is the adjoint operator of $\mathcal{A}$ in the Hilbert space $L^2(\mathbb{R}^2)$. By symmetry of the jump measures, the resulting nonlocal Fokker--Planck equation is
\begin{equation}
\label{eq:mixed-fokker-planck}
\begin{aligned}
\frac{\partial p}{\partial t}
={}
&-\partial_{\hat{t}}(f_{1}p)
-\partial_{\hat{s}}(f_{2}p)
+\frac{d_1}{2}\partial_{\hat{t}\hat{t}}p
+\frac{d_2}{2}\partial_{\hat{s}\hat{s}}p\\
&+\sigma_1^{\alpha_1}c_{\alpha_1}
\int_{\mathbb{R}\setminus\{0\}}
\frac{
p(x+ye_1,t)-p(x,t)
}{
|y|^{1+\alpha_1}
}\,dy
+
\sigma_2^{\alpha_2}c_{\alpha_2}
\int_{\mathbb{R}\setminus\{0\}}
\frac{
p(x+ye_2,t)-p(x,t)
}{
|y|^{1+\alpha_2}
}\,dy.
\end{aligned}
\end{equation}

The drifts transport probability mass, the Gaussian terms produce local diffusion, and the nonlocal terms redistribute probability mass through jumps. These mechanisms shape fluctuations near the ON and OFF states, and vary the redistribution of probability mass. 

For the baseline experiment, the initial state is sampled from a bivariate Gaussian distribution centered at the deterministic ON equilibrium. With mean $\mu_0=E_{\mathrm{on}}$ and positive definite covariance matrix $\Sigma_0$, the initial density is
\begin{equation}
\label{eq:initial-gaussian-density}
p(x,0)
=
\frac{1}{2\pi\sqrt{\det\Sigma_0}}
\exp\left[
-\frac12
(x-\mu_0)^{\mathsf T}
\Sigma_0^{-1}
(x-\mu_0)
\right].
\end{equation}
The initial covariance specifies the uncertainty in the initial temperature and salinity contrasts. Other initial means are considered in the numerical experiments to examine the influence of the initial state.

On the full state space, the probability density satisfies
\begin{equation}
\label{eq:density-normalization}
p(x,t)\geq0,
\qquad
\int_{\mathbb{R}^2}p(x,t)\,dx=1.
\end{equation}
The density of the circulation strength $\hat{\Psi}=\hat{T}-\hat{S}$ is
\begin{equation}
\label{eq:circulation-density}
p_{\hat{\Psi}}(\psi,t)
=
\int_{\mathbb{R}}p(\psi+\hat{s},\hat{s},t)\,d\hat{s}.
\end{equation}
It relates the joint temperature-salinity distribution to the forward and reverse circulation regimes.

For each fixed deterministic parameter set in the bistable regime, let $B_{\mathrm{on}}$ and $B_{\mathrm{off}}$ denote the corresponding basins of attraction. Their instantaneous occupancy probabilities are
\begin{equation}
\label{eq:basin-occupancy}
\begin{aligned}
P_{\mathrm{on}}(t)
&=
\int_{B_{\mathrm{on}}}p(x,t)\,dx,\\
P_{\mathrm{off}}(t)
&=
\int_{B_{\mathrm{off}}}p(x,t)\,dx.
\end{aligned}
\end{equation}
These quantities measure the probability of occupying each basin at the observation time.


\section{Numerical Simulations and Results}\label{sec:numerical-results}
The preceding section formulates a stochastic Stommel two-box model~\eqref{eq:mixed-amoc} driven by Gaussian and L\'evy noise, and derives the associated Fokker--Planck equation~\eqref{eq:mixed-fokker-planck}. This equation describes probability density evolution under drift, local diffusion, and nonlocal jumps. Monte Carlo simulations are used to estimate the joint probability density of temperature and salinity differences, and calculate the probability density of circulation strength $\hat{\Psi}=\hat{T}-\hat{S}$. At each time step, the drift is integrated by Strang splitting, and independent Gaussian and symmetric $\alpha$-stable increments are then added. For a time step $h$, standard normal and symmetric $\alpha$-stable samples are multiplied by $\sqrt{d_i h}$ and $\sigma_i h^{1/\alpha}$ for $i=1,2$ to generate the noise increments in each coordinate. The simulations utilize $N=10^6$ trajectories with $h=0.002$ over $0\leq t\leq50$. Moreover, we compute the ON and OFF basin occupancy probabilities to quantify the redistribution of probability mass between the two basins over time. Comparing these quantities helps us clarify how local concentration near equilibria is related to probability redistribution between basins over finite times.

We first compare ensemble distributions across initial conditions, freshwater forcing levels, and noise parameters, and then simulate trajectories to examine how the circulation responds to perturbations.

\subsection{Baseline evolution near the ON equilibrium}

\begin{figure}[!t]
    \centering
    \includegraphics[
        width=\linewidth,
        height=0.60\textheight,
        keepaspectratio
    ]{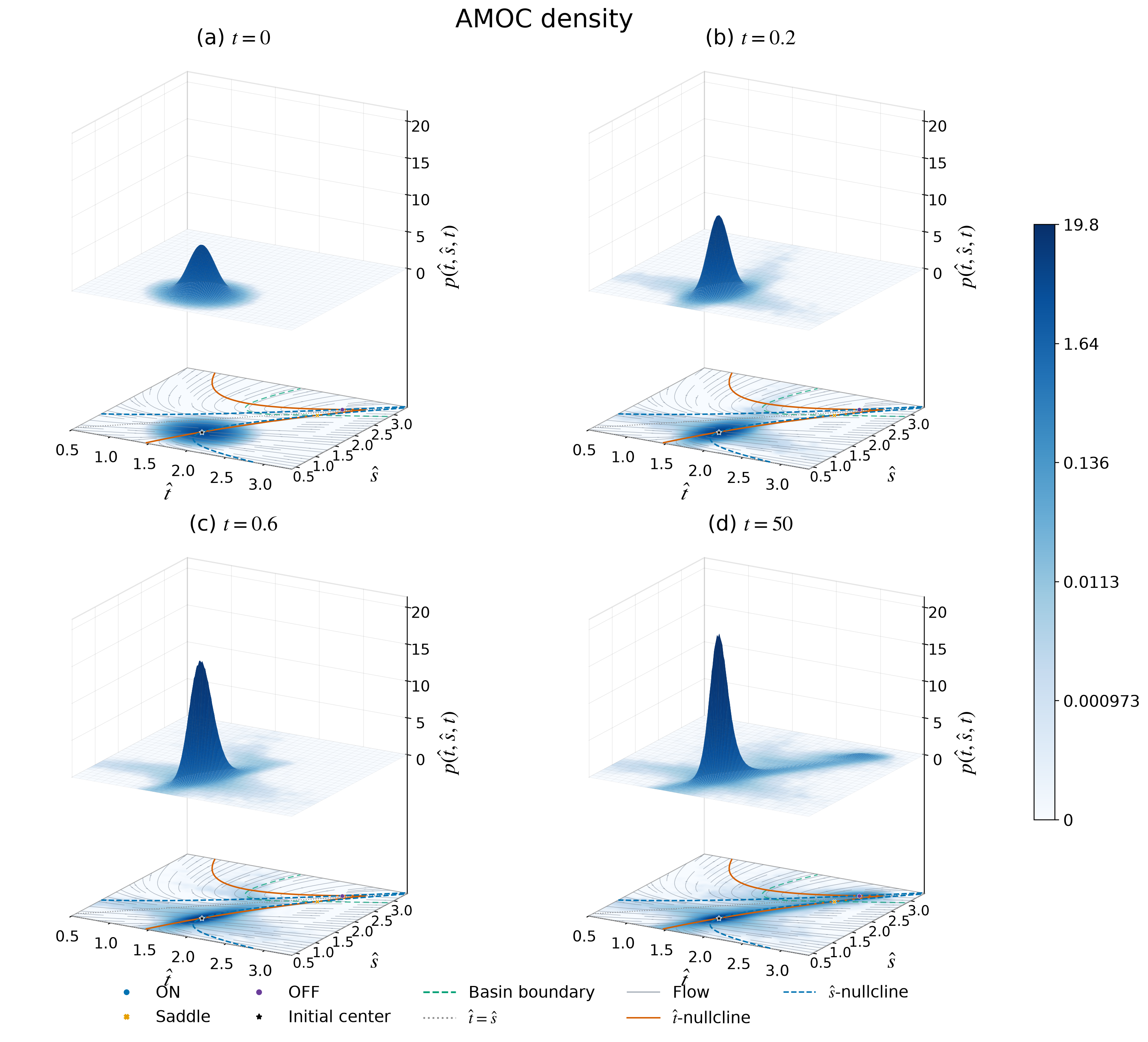}
    \caption{Evolution of the joint probability density $p(\hat{t},\hat{s},t)$ from a Gaussian initial distribution centered at $(\hat{t}_{0},\hat{s}_{0})= (T_\mathrm{on},S_\mathrm{on})\approx(1.8055,1.1440)$. The parameters are $(\eta_1,\eta_2,\eta_3)=(3,1.1,0.3)$, $d_1=d_2=0.001$, $\alpha_1=\alpha_2=1.5$, and $\sigma_1=\sigma_2=0.05$. (a)--(d) correspond to $t=0,\,0.2,\,0.6,\,50$. The bottom projections show the density together with the deterministic equilibria, nullclines, basin boundary, and flow; the star marks the initial distribution center.}
    \label{fig:figure3-4panels-on-joint}
\end{figure}

The baseline experiment examines the evolution of the probability distribution near the ON equilibrium and the redistribution of probability mass between the ON and OFF basins under stochastic perturbations. The initial Gaussian distribution is centered at $(\hat{t}_{0},\hat{s}_{0})=(T_{\mathrm{on}},S_{\mathrm{on}})\approx(1.8055,1.1440)$, with most samples lying in the ON basin. This experiment provides a reference for the subsequent parameter and initial-condition comparisons.

Fig.~\ref{fig:figure3-4panels-on-joint} displays the evolution of $p(\hat{t},\hat{s},t)$ at $t=0,\,0.2,\,0.6,\,50$. The bottom projections include the deterministic phase-space structure, providing a geometric reference for interpreting where the distribution concentrates, how it spreads, and where secondary peaks form. During the early stage, the main peak becomes narrower and higher while remaining close to the ON equilibrium, as shown in Figs.~\ref{fig:figure3-4panels-on-joint}(a)--(c). This local adjustment provides a simplified representation of the recovery of forward AMOC circulation following small perturbations. The density projection onto the bottom plane also becomes more directionally elongated, reflecting differences in how the deterministic flow restores temperature and salinity perturbations. As the joint probability density $p(\hat{t},\hat{s},t)$ evolves, a weak secondary peak develops near the OFF equilibrium and becomes visible at $t=50$ in Fig.~\ref{fig:figure3-4panels-on-joint}(d), while the main peak retains its dominance. This evolution reflects the combined effects of local restoring dynamics near the ON equilibrium and stochastic perturbations that redistribute probability mass from the ON basin to the OFF basin.

\begin{figure}[!t]
    \centering
    \includegraphics[width=\linewidth]{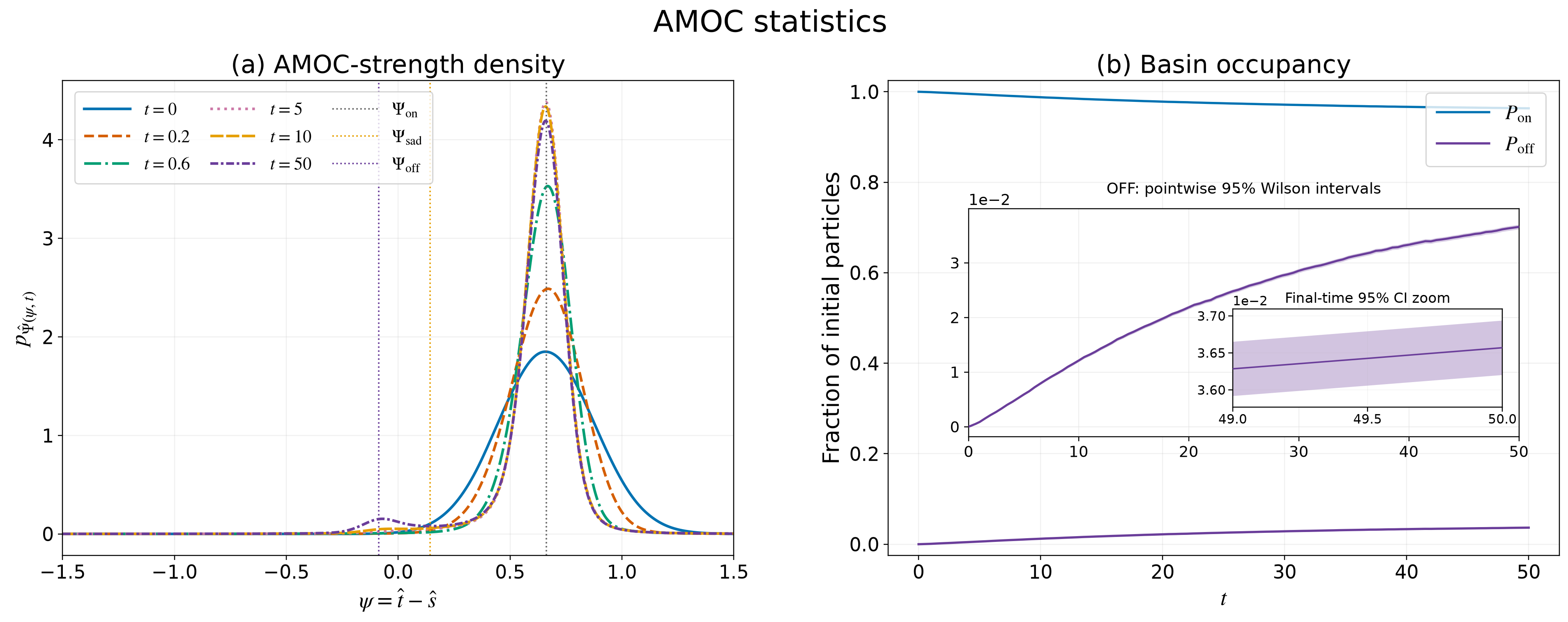}
    \caption{Circulation-strength density and basin occupancy probabilities for $(\eta_1,\eta_2,\eta_3)=(3,1.1,0.3)$, $d_1=d_2=0.001$, $\alpha_1=\alpha_2=1.5$, and $\sigma_1=\sigma_2=0.05$. The Gaussian initial distribution is centered at the $(T_\mathrm{on},S_\mathrm{on})\approx(1.8055,1.1440)$. (a) Probability density of $\hat{\Psi}=\hat{T}-\hat{S}$ at $t=0,\,0.2,\,0.6,\,5,\,10,\,50$; vertical dotted lines mark the circulation strengths of the ON equilibrium, saddle, and OFF equilibrium. (b) ON and OFF basin occupancy probabilities. The insets show the OFF occupancy probability with pointwise $95\%$ Wilson confidence intervals, including a magnified view over $t\in[49,50]$.}
    \label{fig:figure4-2panels-on-joint}
\end{figure}

Fig.~\ref{fig:figure4-2panels-on-joint}(a) displays the evolution of the probability density of the circulation strength $\hat{\Psi}$, initially centered at $\Psi_{\mathrm{on}}\approx0.66$. The main peak becomes higher and narrower at early times, consistent with the concentration of the joint density near the ON equilibrium. The similar peak shapes at $t=5$ and $t=10$ indicate that local changes in the density slow down. At $t=50$, the ON peak decreases slightly in height, and a weak secondary peak emerges near $\Psi_{\mathrm{off}}\approx-0.09$, resulting in a bimodal density with a dominant ON peak. Fig.~\ref{fig:figure4-2panels-on-joint}(b) demonstrates that nearly all samples initially lie in the ON basin. As the simulation progresses, the ON occupancy probability gradually decreases while the OFF occupancy probability increases. At $t=50$, the ON and OFF occupancy probabilities are approximately $96.34\%$ and $3.66\%$, respectively. The narrow pointwise $95\%$ Wilson confidence intervals indicate low sampling uncertainty in the estimated OFF occupancy probability.

These results offer two complementary perspectives on the stochastic evolution of the AMOC. The position and width of the main peak characterize the typical circulation state and fluctuations around it, while the basin occupancy probabilities quantify the redistribution of probability mass between the two basins of attraction. Figs.~\ref{fig:figure4-2panels-on-joint}(a)--(b) together reveal that the OFF basin occupancy probability continues to rise even after changes in the shape of the dominant ON peak slow down. This finding motivates the analysis of trajectories in Section~\ref{trajectories} to examine how they cross the basin boundary and subsequently evolve.

\subsection{Dependence on initial conditions}
\begin{figure}[!t]
    \centering
    \includegraphics[
        width=\linewidth,
        height=0.60\textheight,
        keepaspectratio
    ]{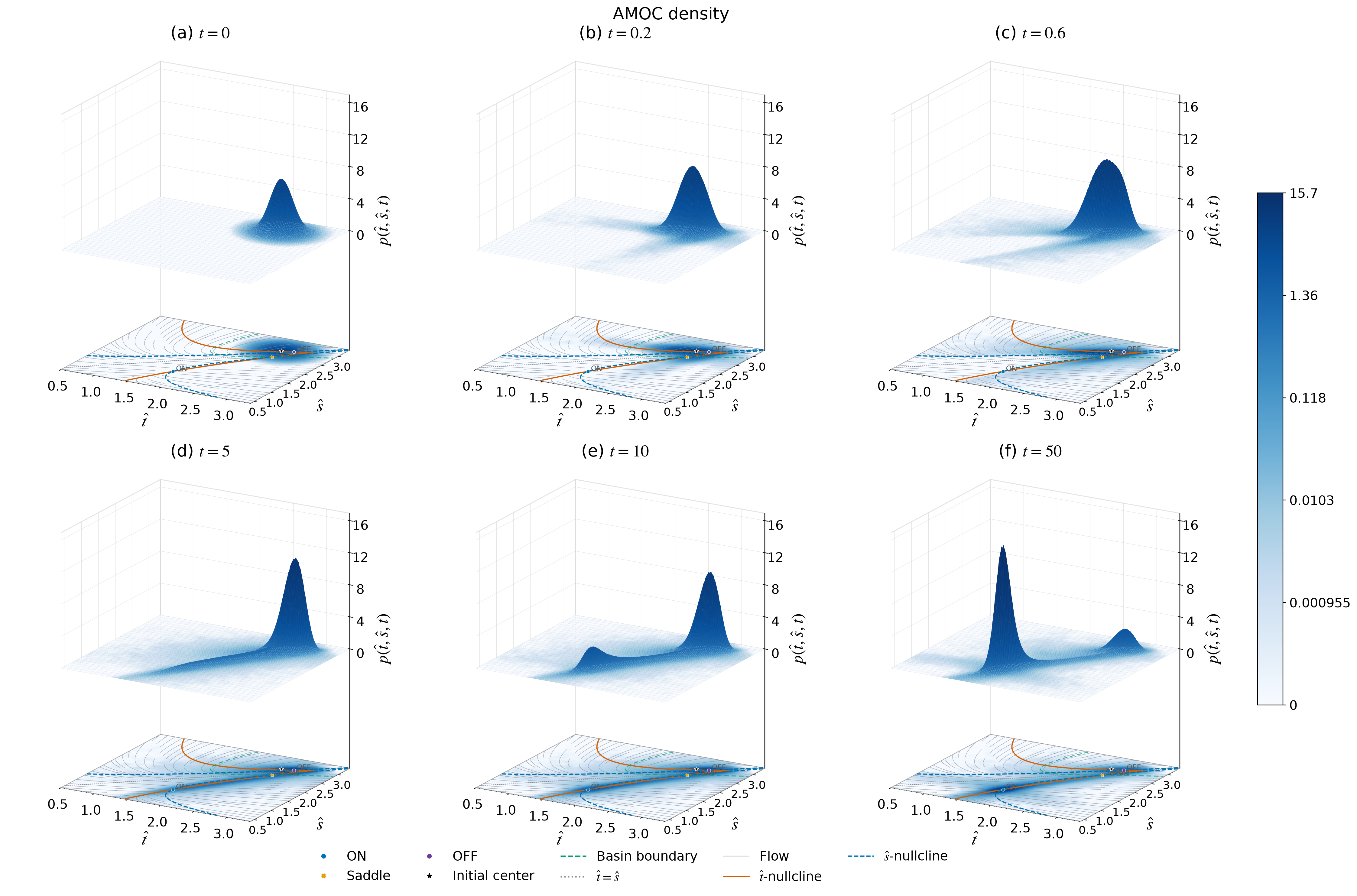}
    \caption{Evolution of the joint probability density $p(\hat{t},\hat{s},t)$ from a Gaussian initial distribution centered at $(\hat{t}_0,\hat{s}_0)=(2.6,2.8)$, primarily within the OFF basin. The parameters are $(\eta_1,\eta_2,\eta_3)=(3,1.1,0.3)$, $d_1=d_2=0.001$, $\alpha_1=\alpha_2=1.5$, and $\sigma_1=\sigma_2=0.05$. (a)--(f) correspond to $t=0,\,0.2,\,0.6,\,5,\,10,\,50$. The bottom projections show the density together with the deterministic equilibria, nullclines, basin boundary, and flow; the star marks the initial distribution center.}
    \label{fig:figure5-joint-6panels}
\end{figure}

\begin{figure}[!t]
    \centering
    \includegraphics[
        width=0.90\linewidth,
        height=0.45\textheight,
        keepaspectratio
    ]{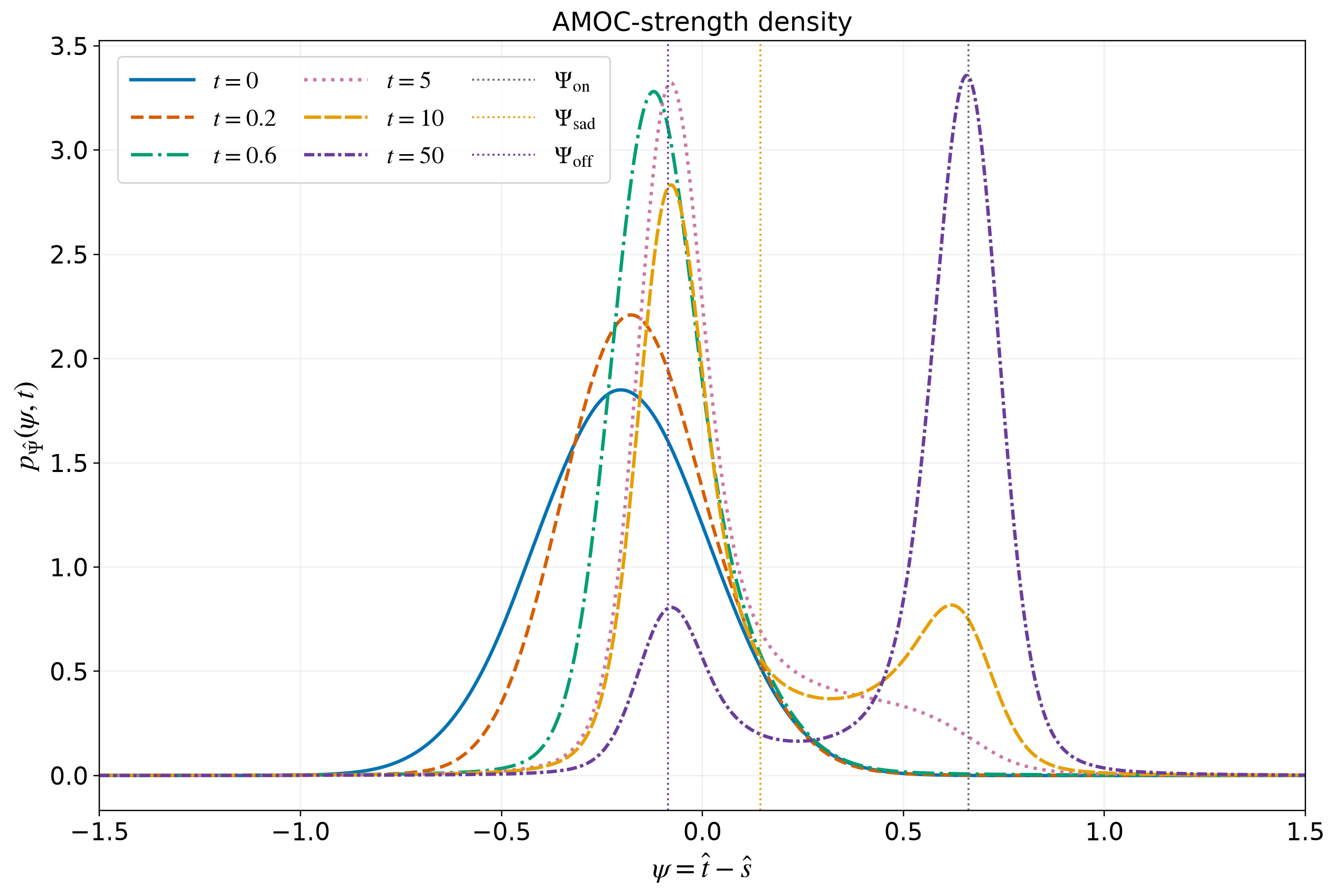}
    \caption{Probability density of circulation strength $\hat{\Psi}=\hat{T}-\hat{S}$ at $t=0,\,0.2,\,0.6,\,5,\,10,\,50$ for a Gaussian initial distribution centered at $(\hat{t}_0,\hat{s}_0)=(2.6,2.8)$. The parameters are $(\eta_1,\eta_2,\eta_3)=(3,1.1,0.3)$, $d_1=d_2=0.001$, $\alpha_1=\alpha_2=1.5$, and $\sigma_1=\sigma_2=0.05$. The initial center corresponds to $\psi_0=-0.2$. Vertical dotted lines mark the deterministic equilibrium circulation strengths $\Psi_{\mathrm{on}}$, $\Psi_{\mathrm{sad}}$, and $\Psi_{\mathrm{off}}$.}
    \label{fig:figure6-amoc-strength-density}
\end{figure}

The second experiment checks how the initial thermohaline state affects finite-time circulation statistics. The initial Gaussian mean is shifted from $(\hat{t}_0,\hat{s}_0)\approx(1.8055,1.1440)$ to $(\hat{t}_0,\hat{s}_0)=(2.6,2.8)$ and placing most samples within the OFF basin. The initial covariance and all parameters remain at their baseline values. Comparing this experiment with the ON-initialized case assesses how the starting location influences local density adjustment and the subsequent allocation of probability between basins. 

The initially broad peak moves toward $(T_\mathrm{off},S_\mathrm{off})$ and grows higher, as shown in Figs.~\ref{fig:figure5-joint-6panels}(a)--(c). The same adjustment is evident in the distribution of circulation strength in Fig.~\ref{fig:figure6-amoc-strength-density}, where the peak narrows and shifts from its initial position at $\psi_0\approx-0.2$ toward $\Psi_{\mathrm{off}}\approx-0.09$. As the distribution evolves, a second peak emerges near the ON equilibrium. By $t=50$, this peak becomes dominant, although a distinct peak remains near the OFF equilibrium in Fig.~\ref{fig:figure5-joint-6panels}(f). This change is also apparent in Fig.~\ref{fig:figure6-amoc-strength-density}, where the peak near $\Psi_{\mathrm{on}}\approx0.66$ overtakes the one near $\Psi_{\mathrm{off}}$. Thus, forward circulation becomes the most probable circulation regime in terms of the circulation-strength density, even though the initial distribution favors reverse circulation.

\begin{figure}[!t]
    \centering
    \includegraphics[
        width=\linewidth,
        height=0.30\textheight,
        keepaspectratio
    ]{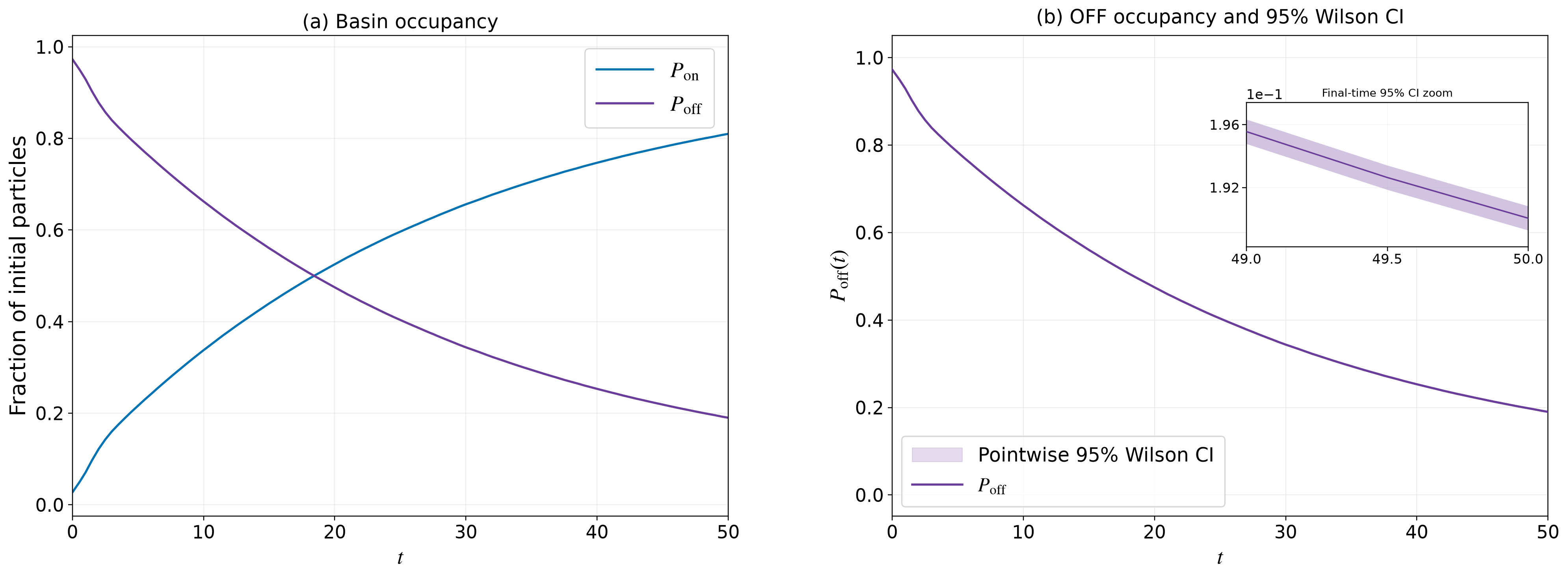}
    \caption{Basin occupancy probabilities for a Gaussian initial distribution centered at $(\hat{t}_0,\hat{s}_0)=(2.6,2.8)$. The parameters are $(\eta_1,\eta_2,\eta_3)=(3,1.1,0.3)$, $d_1=d_2=0.001$, $\alpha_1=\alpha_2=1.5$, and $\sigma_1=\sigma_2=0.05$. (a) ON and OFF occupancy probabilities over $0\leq t\leq50$. (b) OFF occupancy probability with pointwise $95\%$ Wilson confidence intervals; the inset magnifies $t\in[49,50]$.}
    \label{fig:figure7-basin-occupancy}
\end{figure}

By the end of the simulated interval, both experiments exhibit bimodal probability distributions with a dominant ON peak, although a larger fraction of the probability mass occupies the OFF basin in the present experiment. The baseline experiment illustrates the persistence of forward circulation, while the present experiment shows how forward circulation becomes prevalent even when the initial temperature and salinity differences favor reverse flow. In the latter case, local restoring dynamics initially draw the probability distribution toward the OFF equilibrium, even as stochastic perturbations redistribute probability mass from the OFF basin to the ON basin. These contrasting behaviors occur under the same prescribed freshwater forcing, suggesting that initial thermohaline conditions play an important role in AMOC adjustment and recovery under stochastic environmental perturbations.

\subsection{Effects of freshwater forcing}\label{freshwater forcing_1.2}
\begin{figure}[!t]
    \centering
    \includegraphics[
        width=\linewidth,
        height=0.60\textheight,
        keepaspectratio
    ]{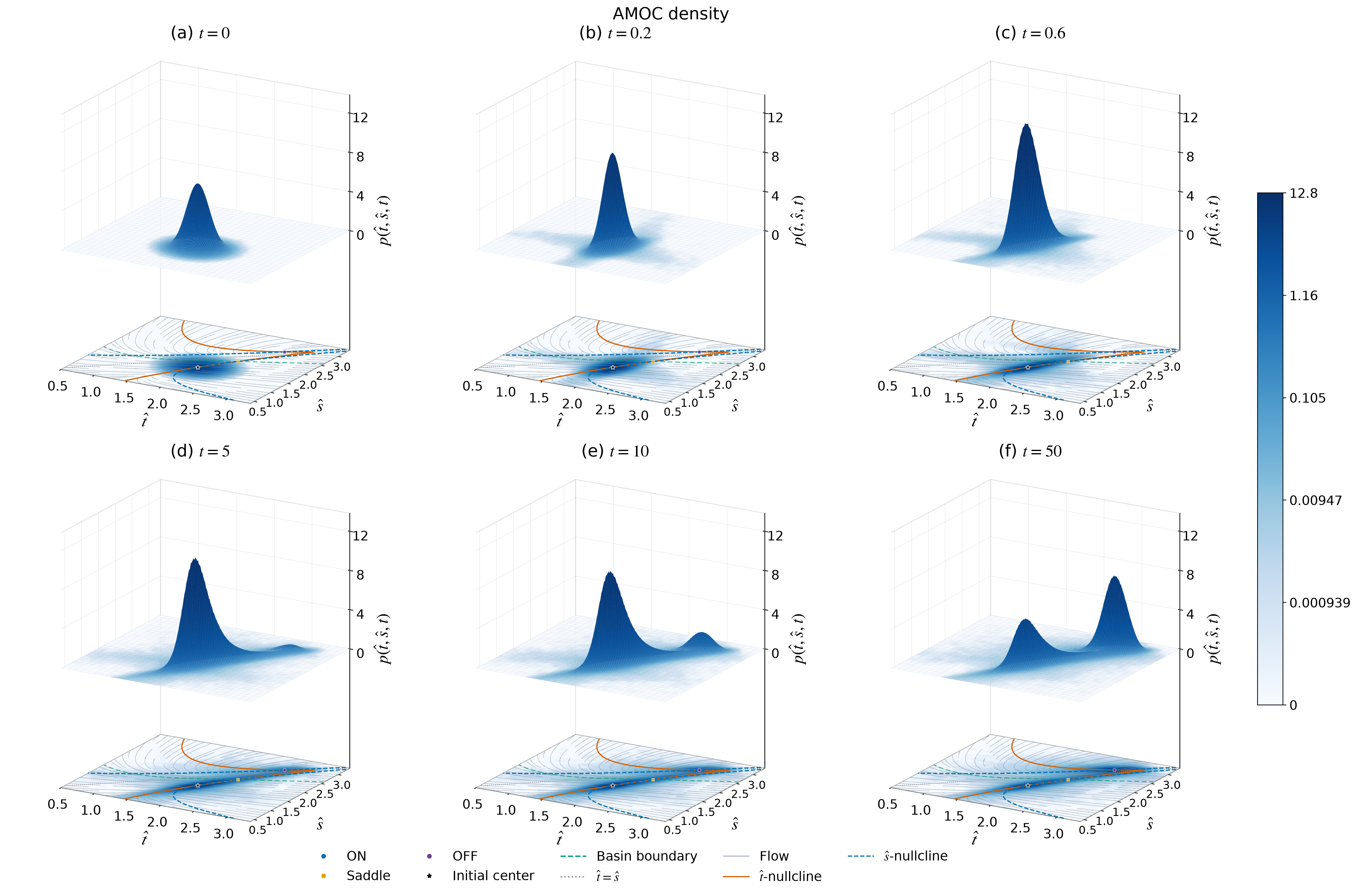}
    \caption{Evolution of the joint probability density
    $p(\hat{t},\hat{s},t)$ for $\eta_2=1.2$, with the initial
    distribution centered at
    $(\hat{t}_{0},\hat{s}_{0})=(T_{\mathrm{on}},S_{\mathrm{on}})=(2,1.5)$.
    Panels (a)--(f) correspond to
    $t=0,\,0.2,\,0.6,\,5,\,10,\,50$.
    The bottom projections show the density together with
    the deterministic phase-space structure for $\eta_2=1.2$.}
    \label{fig:figure8-joint-density}
\end{figure}

This experiment examines how stronger freshwater forcing affects the probability distribution of circulation states within the bistable regime. The forcing parameter $\eta_2$ is increased from $1.1$ to $1.2$, with $\eta_1=3$, $\eta_3=0.3$, and the baseline noise parameters is retained. Stronger freshwater forcing increases the salinity contrast opposing thermal driving and reduces the ON equilibrium circulation strength from approximately $0.6616$ to $0.5$. The initial Gaussian distribution is centered at $(\hat{t}_{\mathrm{0}},\hat{s}_{\mathrm{0}})=(T_{\mathrm{on}},S_{\mathrm{on}})=(2,1.5)$, with the same covariance as in the baseline experiment. 

Increasing $\eta_2$ alters the equilibria and the boundary between their basins of attraction, as illustrated by the deterministic phase-space structure beneath the density surfaces in Figs.~\ref{fig:figure8-joint-density}. The early adjustment resembles that of the baseline experiment. In Figs.~\ref{fig:figure8-joint-density}(a)--(c), the initially broad peak narrows and grows higher while remaining close to the ON equilibrium. The difference from the baseline experiment becomes more pronounced as probability accumulates near the OFF equilibrium. At $t=5$, the ON peak remains dominant, but a slight rise in density is already visible near OFF in Fig.~\ref{fig:figure8-joint-density}(d). By $t=10$, this feature develops into a distinct secondary peak, while the ON peak decreases in height, as shown in Fig.~\ref{fig:figure8-joint-density}(e). At $t=50$, Fig.~\ref{fig:figure8-joint-density}(f) illustrates a higher peak near OFF and a broader lower peak near ON, whereas the OFF peak in the baseline experiment remains weak at the same time.

\begin{figure}[t]
    \centering
    \includegraphics[
        width=0.90\linewidth,
        height=0.45\textheight,
        keepaspectratio
    ]{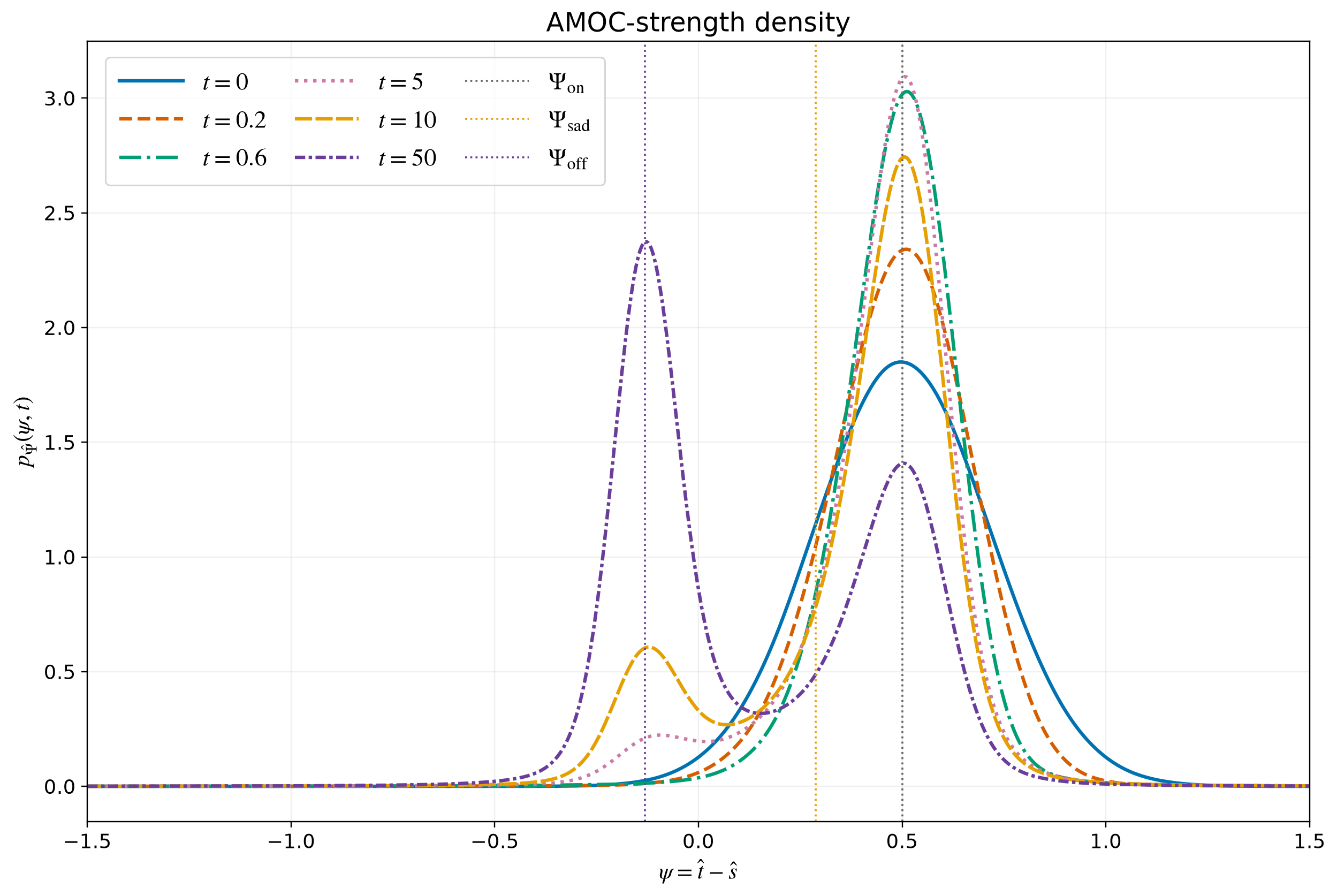}
    \caption{Probability density of circulation strength $\hat{\Psi}=\hat{T}-\hat{S}$ at $t=0,\,0.2,\,0.6,\,5,\,10,\,50$ under increased freshwater forcing. The parameters are $(\eta_1,\eta_2,\eta_3)=(3,1.2,0.3)$, $d_1=d_2=0.001$, $\alpha_i=1.5$, and $\sigma_i=0.05$ for $i=1,2$. The Gaussian initial distribution is centered at $(\hat{t}_0,\hat{s}_0)=(2,1.5)$, corresponding to $\Psi_{\mathrm{on}}=0.5$.  Vertical dotted lines mark the deterministic equilibrium circulation strengths $\Psi_{\mathrm{on}}$, $\Psi_{\mathrm{sad}}$, and $\Psi_{\mathrm{off}}$.}
    \label{fig:figure9-amoc-strength-density}
\end{figure}

The probability density of circulation strength in Fig.~\ref{fig:figure9-amoc-strength-density} demonstrates this process from a one-dimensional statistical perspective. At early times, the density is concentrated near $\Psi_{\mathrm{on}}=0.5$. The main peak grows higher and narrower over time, consistent with the local concentration observed in the joint density. During the intermediate stage, the distribution extends toward smaller $\psi$, and a secondary peak gradually forms near $\Psi_{\mathrm{off}}\approx-0.13$. By $t=10$, the secondary peak at negative $\psi$ is clearly visible, although the forward circulation peak remains higher. By $t=50$, the reverse circulation peak grows further and exceeds the forward circulation peak in height.

\begin{figure}[!t]
    \centering
    \includegraphics[
        width=\linewidth,
        height=0.30\textheight,
        keepaspectratio
    ]{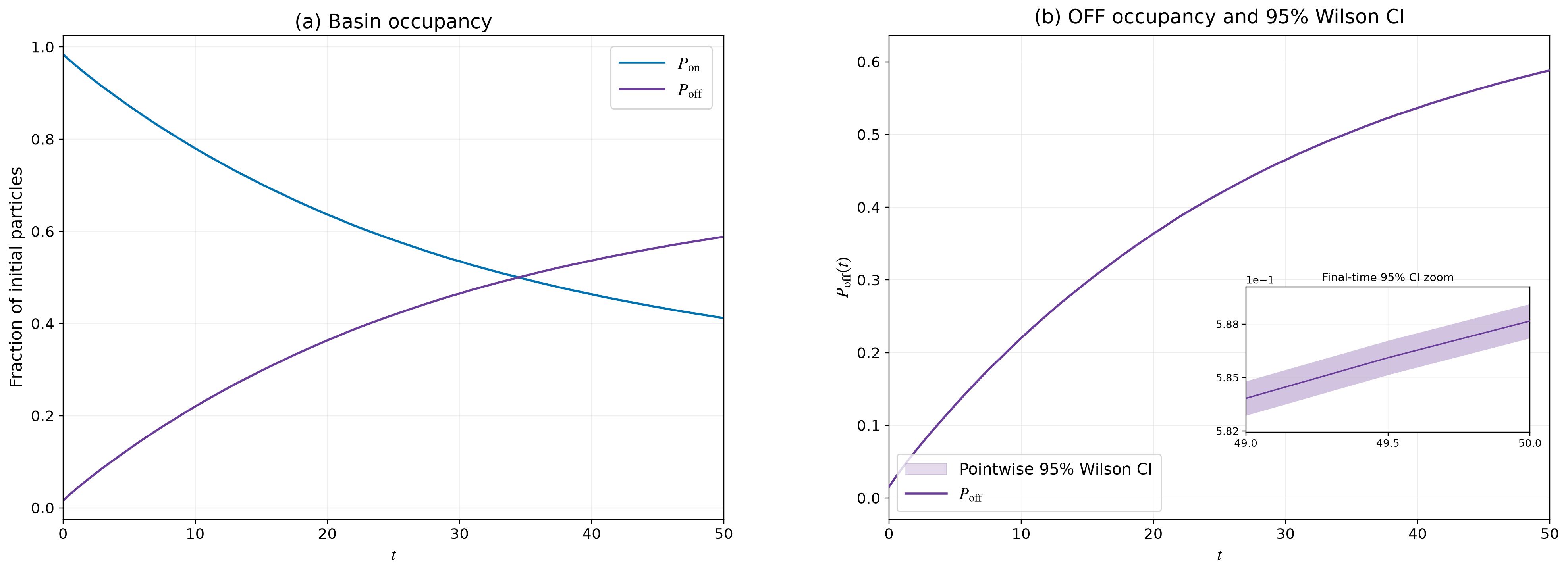}
    \caption{Basin occupancy probabilities under increased freshwater forcing, with $(\eta_1,\eta_2,\eta_3)=(3,1.2,0.3)$, $d_1=d_2=0.001$, $\alpha_i=1.5$, and $\sigma_i=0.05$ for $i=1,2$. The Gaussian initial distribution is centered at the ON equilibrium $(2,1.5)$. (a) ON and OFF occupancy probabilities over $0\leq t\leq50$. (b) OFF occupancy probability with pointwise $95\%$ Wilson confidence intervals; the inset magnifies $t\in[49,50]$.}
    \label{fig:figure10-basin-occupancy}
\end{figure}

The basin occupancy probabilities further quantify these changes. As displayed in Fig.~\ref{fig:figure10-basin-occupancy}(a), the initial ON and OFF basin occupancy probabilities are approximately $0.985$ and $0.015$, respectively. These values reflect the initial distribution centered on the forward circulation state. Subsequently, $P_{\mathrm{on}}(t)$ steadily decreases, while $P_{\mathrm{off}}(t)$ gradually increases. The curves intersect near $t\approx35$, marking a shift in probability dominance from the ON basin to the OFF basin. By $t=50$, the OFF and ON basin occupancy probabilities reach approximately $0.588$ and $0.412$. Thus, reverse circulation has a higher occupancy probability at later times, while a substantial proportion of samples remain in the forward circulation state. Over $t\in[49,50]$, $P_{\mathrm{off}}(t)$ continues to increase slowly, with the shaded band in the inset of Fig.~\ref{fig:figure10-basin-occupancy}(b) representing the pointwise $95\%$ Wilson confidence intervals.

Although the initial distribution is centered near $(T_\mathrm{on},S_\mathrm{on})$ in both the baseline experiment and the present experiment, the subsequent redistribution of probability mass differs substantially. Over the finite simulation interval $0\leq t\leq50$, the OFF basin gains only a small fraction of the probability mass under baseline forcing ($\eta_2=1.1$), whereas under stronger forcing ($\eta_2=1.2$), its occupancy probability gradually increases and eventually exceeds that of the ON basin. Since both forcing values lie below the saddle-node bifurcation threshold $\eta_{2,\mathrm{SN}}\approx1.220115$, the redistribution of probability mass toward the OFF basin occurs while the ON equilibrium remains metastable. In the high-latitude North Atlantic, freshening lowers seawater density and inhibits sinking. In the model~\eqref{eq:mixed-amoc}, this freshening is represented by increasing the freshwater forcing parameter $\eta_2$. These results suggest that stronger freshwater forcing not only weakens forward circulation at equilibrium but also reduces its persistence under stochastic environmental perturbations.

\subsection{Effects of noise characteristics}
\subsubsection{Lévy stability index}
\begin{figure}[t]
    \centering
    \includegraphics[
        width=\linewidth,
        height=0.60\textheight,
        keepaspectratio
    ]{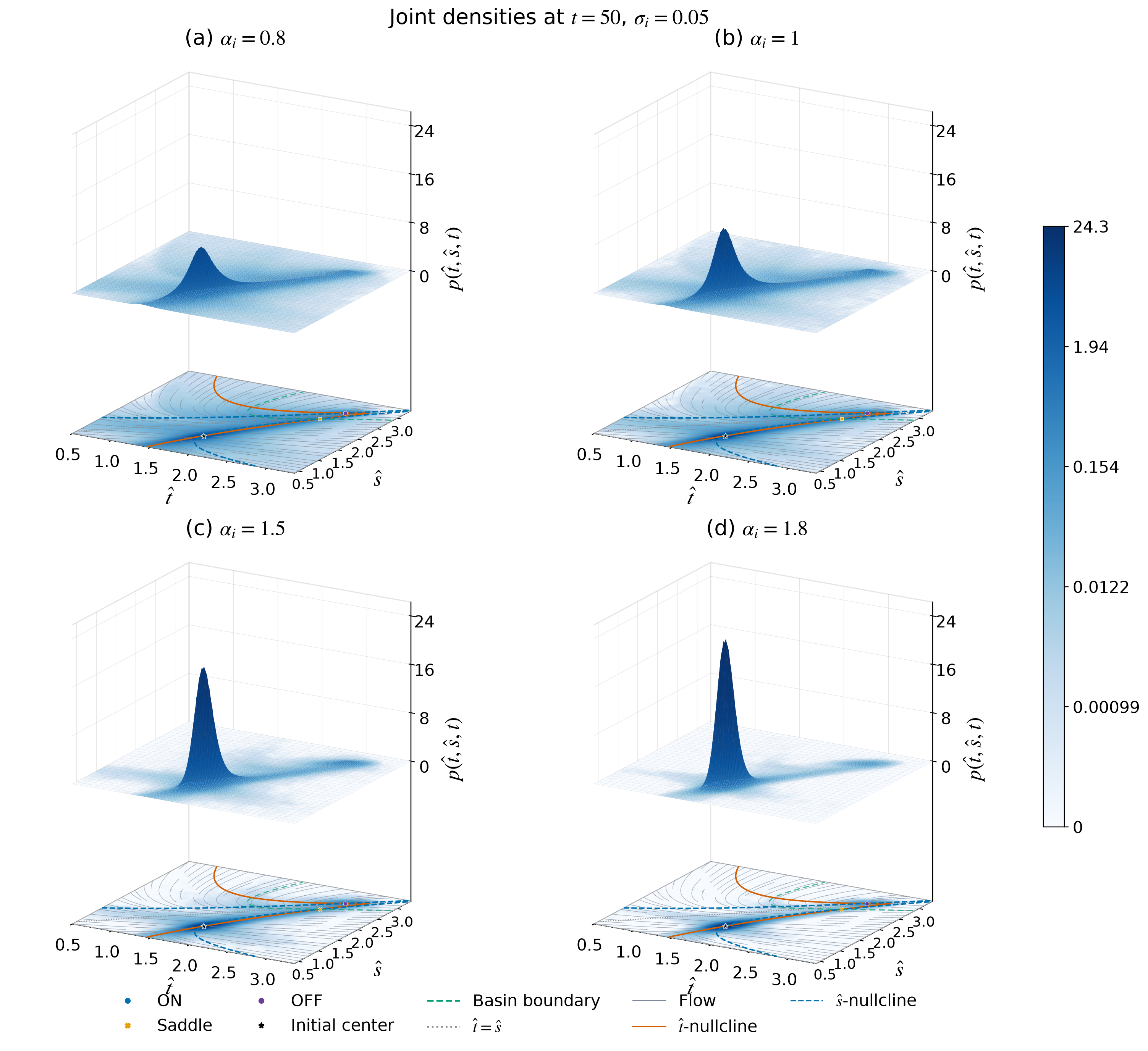}
    \caption{Joint probability densities $p(\hat{t},\hat{s},50)$ for different L\'evy stability indices at $t=50$: (a) $\alpha_i=0.8$, (b) $\alpha_i=1$, (c) $\alpha_i=1.5$, and (d) $\alpha_i=1.8$. The fixed parameters are $(\eta_1,\eta_2,\eta_3)=(3,1.1,0.3)$, $d_1=d_2=0.001$, and $\sigma_i=0.05$ for $i=1,2$. All cases use the same Gaussian initial distribution centered at $(T_\mathrm{on},S_\mathrm{on})\approx(1.8055,1.1440)$. The bottom projections show the densities overlaid on the common deterministic phase-space structure.}
    \label{fig:figure11-alpha-joint-densities}
\end{figure}

Building on the preceding experiments on initial conditions and freshwater forcing, this experiment analyzes how the tail behavior of Lévy noise shapes the finite-time joint distribution. The L\'evy stability index takes the values $\alpha_i=0.8,1.0,1.5,1.8$, while the Lévy noise scale coefficient remains $\sigma_i=0.05$ for $i=1,2$ and the Gaussian noise parameters are $d_1=d_2=0.001$. All cases use the baseline deterministic parameters and the same Gaussian initial distribution centered at $(T_\mathrm{on},S_\mathrm{on})$. Smaller $\alpha_i$ correspond to heavier tails in the distribution of stable increments. The joint densities at $t=50$ are compared to examine how $\alpha_i$ affects the concentration and spread of probability mass around the ON equilibrium.

\begin{table}[t]
    \centering
    \renewcommand{\arraystretch}{1.5}
    \arrayrulecolor{gray}

    \begin{tabularx}{0.90\linewidth}{
        |>{\hsize=0.667\hsize\centering\arraybackslash}X
        |>{\hsize=1.333\hsize\centering\arraybackslash}X|
    }
        \hline
        \rowcolor[RGB]{232,242,250}
        $\alpha_i$ & \textbf{Joint fraction} \\
        \hline
        $0.8$ & $0.997104$ \\
        \hline
        $1$   & $0.999129$ \\
        \hline
        $1.5$ & $0.999960$ \\
        \hline
        $1.8$ & $0.999994$ \\
        \hline
    \end{tabularx}

    \arrayrulecolor{black}

    \caption{Sample coverage at $t=50$ for
    $\alpha_i=0.8,\,1,\,1.5,\,1.8$, with
    $(\eta_1,\eta_2,\eta_3)=(3,1.1,0.3)$,
    $d_1=d_2=0.001$, and $\sigma_1=\sigma_2=0.05$.
    The initial distribution and numerical settings are the same
    as in Fig.~\ref{fig:figure11-alpha-joint-densities}.
    ``Joint fraction'' is the fraction of samples within the domain
    $(\hat{t},\hat{s})\in[-6,6]\times[-6,6]$.}
    \label{tab:table-sampling-diagnostics-alpha}
\end{table}

Fig.~\ref{fig:figure11-alpha-joint-densities} demonstrates that the main density peak remains near $(T_\mathrm{on},S_\mathrm{on})$ for all four stability indices, but its height, width, and surrounding density differ substantially. For $\alpha_i=0.8$ and $\alpha_i=1$, the main peak is relatively low and broad, with an extensive low-density region around it. The bottom projections also show greater spatial spread. As $\alpha$ increases to $1.5$ and $1.8$, the main peak near ON euqilibrium becomes higher and narrower, while the surrounding low-density region becomes less extensive, indicating stronger local concentration. Table.~\ref{tab:table-sampling-diagnostics-alpha} complements this density comparison by displaying sample coverage. Joint fraction denotes the proportion of samples at $t=50$ that lie within the domain used for joint density estimation, relative to the total initial sample count. For all considered values of $\alpha_i$, the sample coverage is at least $99.71\%$, with the lowest value occurring at $\alpha_i=0.8$.

The observed differences are attributed to the tail behavior of the L\'evy noise. At fixed $\sigma_i$, smaller values of $\alpha_i$ correspond to heavier tails in the distribution of L\'evy increments, making large-amplitude jumps more likely and promoting the redistribution of probability mass into regions farther from the ON equilibrium. In contrast, at larger $\alpha_i$, the probability distribution exhibits stronger local concentration near ON. Thus, the stability index regulates the balance between local concentration and spatial spread over the finite simulation interval. In physical terms, a smaller $\alpha_i$ represents an idealized forcing regime in which unusually large changes in temperature or salinity contrast are more likely. One possible physical analogue is a strong freshwater pulse that rapidly freshens high-latitude waters and drives the system away from the thermohaline conditions associated with the ON equilibrium.

\subsubsection{Lévy noise amplitude}\label{Lévy noise amplitude}
This experiment complements the preceding analysis by varying the L\'evy noise amplitude $\sigma_i$ while keeping the stability index $\alpha_i=1.5$ fixed. The amplitude coefficient takes the values $\sigma_i=0,0.025,0.05,0.1$ for $i=1,2$. The drift parameters, Gaussian noise parameters, and initial distribution are identical to those of the baseline experiment. The case $\sigma_i=0,\ i=1,2$ provides a Gaussian-only reference, while positive values introduce jump perturbations of increasing amplitude. Comparing the joint densities at $t=50$ assesses how the jump amplitude affects local concentration near $(T_\mathrm{on},S_\mathrm{on})$ and the spatial extent of the distribution under the same background thermohaline conditions.

\begin{figure}[H]
    \centering
    \includegraphics[
        width=\linewidth,
        height=0.60\textheight,
        keepaspectratio
    ]{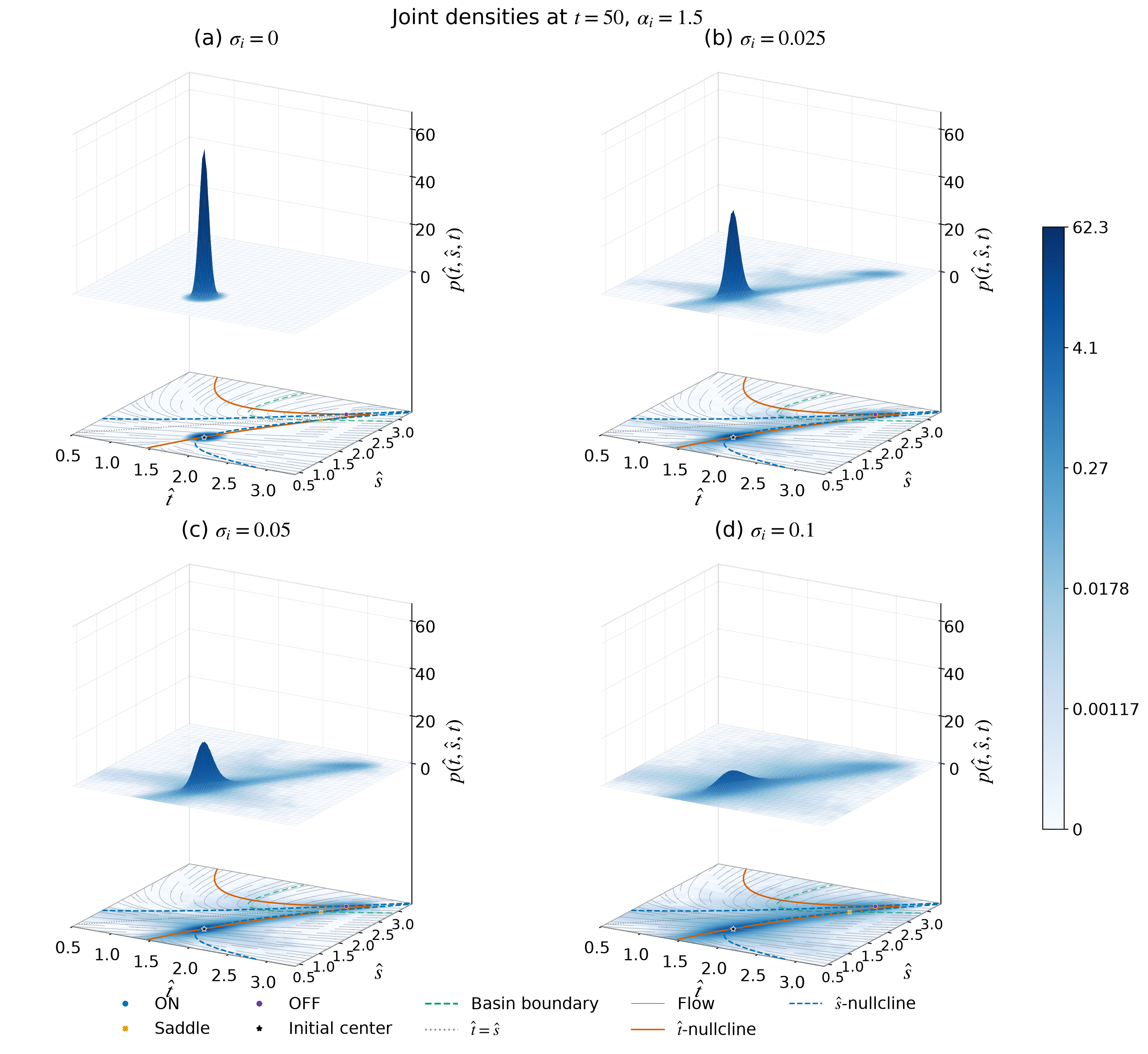}
    \caption{Joint probability densities $p(\hat{t},\hat{s},50)$ for different L\'evy noise amplitudes: (a) $\sigma_i=0$, (b) $\sigma_i=0.025$, (c) $\sigma_i=0.05$, and (d) $\sigma_i=0.1$. The fixed parameters are $(\eta_1,\eta_2,\eta_3)=(3,1.1,0.3)$, $d_1=d_2=0.001$, and $\alpha_1=\alpha_2=1.5$. All cases use the same Gaussian initial distribution centered at $(T_\mathrm{on},S_\mathrm{on})\approx(1.8055,1.1440)$. At $\sigma_i=0$, Gaussian forcing remains active. The bottom projections show the densities overlaid on the common deterministic phase-space structure.}
    \label{fig:figure12-sigma-joint-densities}
\end{figure}

Fig.~\ref{fig:figure12-sigma-joint-densities} shows that the main density peak remains near the ON equilibrium for all values of $\sigma_i$, while its height, width, and surrounding density vary substantially. At $\sigma_i=0$, probability mass is concentrated near the ON equilibrium, forming a tall narrow main peak, with its bottom projection confined to a small region of the temperature--salinity plane. At $\sigma_i=0.025$, the main peak decreases markedly in height, the surrounding distribution broadens, and a low-density structure emerges toward the OFF region. As $\sigma_i$ increases further to $0.05$ and $0.1$, the main peak becomes lower and broader, while the surrounding density becomes more pronounced. At $\sigma_i=0.1$, the bottom projection covers a wider region, extending toward the vicinity of the OFF equilibrium. These changes indicate that increasing the L\'evy noise scale weakens local concentration near the ON equilibrium and promotes the spatial spread of probability mass.

\begin{table}[t]
    \centering
    \renewcommand{\arraystretch}{1.5}
    \arrayrulecolor{gray}

    \begin{tabularx}{0.90\linewidth}{
        |>{\hsize=0.667\hsize\centering\arraybackslash}X
        |>{\hsize=1.333\hsize\centering\arraybackslash}X|
    }
        \hline
        \rowcolor[RGB]{232,242,250}
        $\sigma_i$ & \textbf{Joint fraction} \\
        \hline
        $0$     & $1.000000$ \\
        \hline
        $0.025$ & $0.999988$ \\
        \hline
        $0.05$  & $0.999960$ \\
        \hline
        $0.1$   & $0.999883$ \\
        \hline
    \end{tabularx}

    \arrayrulecolor{black}

    \caption{Sample coverage at $t=50$ for
    $\sigma_i=0,\,0.025,\,0.05,\,0.1$, with
    $(\eta_1,\eta_2,\eta_3)=(3,1.1,0.3)$,
    $d_1=d_2=0.001$, and $\alpha_1=\alpha_2=1.5$.
    The initial distribution and numerical settings are the same
    as in Fig.~\ref{fig:figure12-sigma-joint-densities}.
    ``Joint fraction'' is the fraction of samples within the domain
    $(\hat{t},\hat{s})\in[-6,6]\times[-6,6]$.}
    \label{tab:table2-sigma-sampling-diagnostics}
\end{table}
   
Table.~\ref{tab:table2-sigma-sampling-diagnostics} illustrates sample coverage for different L\'evy noise scales. At $\sigma_i=0$, the joint fraction is $1.0$ and gradually decreases as $\sigma_i$ increases. At $\sigma_i=0.05$, the joint fraction is $0.99996$. At $\sigma_i=0.1$, it declines to $0.999883$, corresponding to a fraction of $0.0117\%$ outside the sampling range. The sampling range covers more than $99.98\%$ of the samples in all cases.

Increasing $\sigma_i$ amplifies the random displacements in temperature and salinity differences induced by L\'evy jumps. The restoring dynamics near the ON equilibrium tend to concentrate probability mass around the forward circulation state, while the local flow shapes the directional spread of the joint density. A small fraction of the probability mass also accumulates near the OFF equilibrium. Thus, increasing $\sigma_i$ broadens the finite-time joint probability distribution without altering the underlying deterministic phase-space structure.

The stability-index and noise-scale experiments demonstrate that $\alpha_i$ and $\sigma_i$ influence the circulation probability distribution through different statistical mechanisms. Decreasing $\alpha_i$ gives the distribution of L\'evy increments heavier tails, increasing the likelihood of exceptionally large perturbations. At fixed $\alpha_i$, increasing a positive $\sigma_i$ scales up the amplitudes of the increments without changing their tail exponent. Within the parameter ranges examined and over the finite simulation interval $0\leq t\leq50$, both decreasing $\alpha_i$ and increasing $\sigma_i$ produce broader spatial distributions and weaker local concentration near the ON equilibrium.

\subsection{Noise-induced tipping in sample trajectories}\label{trajectories}

The preceding experiments describe the ensemble evolution of circulation states through probability densities and basin occupancy probabilities. This section examines sample trajectories to characterize the sequence of perturbation, basin crossing, and subsequent adjustment. Phase-plane trajectories reveal where these changes occur relative to the deterministic basin boundary, while the corresponding circulation-strength time series describe their timing and duration.

\subsubsection{Effects of freshwater forcing}

The statistical results in Section~\ref{freshwater forcing_1.2} show that freshwater forcing alters the finite-time probability distribution of circulation states. To examine how these changes manifest in trajectories, this section compares temperature--salinity phase trajectories and circulation strength time series for $\eta_2=1.1,1.15,1.2,1.21$. The remaining parameters are fixed at $\eta_1=3$, $\eta_3=0.3$, $\alpha_i=1.5$, $\sigma_i=0.05$, and $d_1=d_2=0.001$, with simulations performed over $0\leq t\leq50$. Trajectories are initialized near the corresponding ON equilibria, using identical initial offsets and identical Gaussian and L\'evy noise increments across all cases. This enables comparison of how the system~\eqref{eq:mixed-amoc} responds to the same perturbation sequence across different levels of freshwater forcing. In each experiment, $\eta_2$ remains constant over time, and all four values lie below the threshold $\eta_{2,\mathrm{SN}}\approx1.220115$. Thus, both the ON and OFF equilibria remain for all four parameter values.

\begin{figure}[!t]
    \centering
    \includegraphics[
        width=\linewidth,
        height=0.60\textheight,
        keepaspectratio
    ]{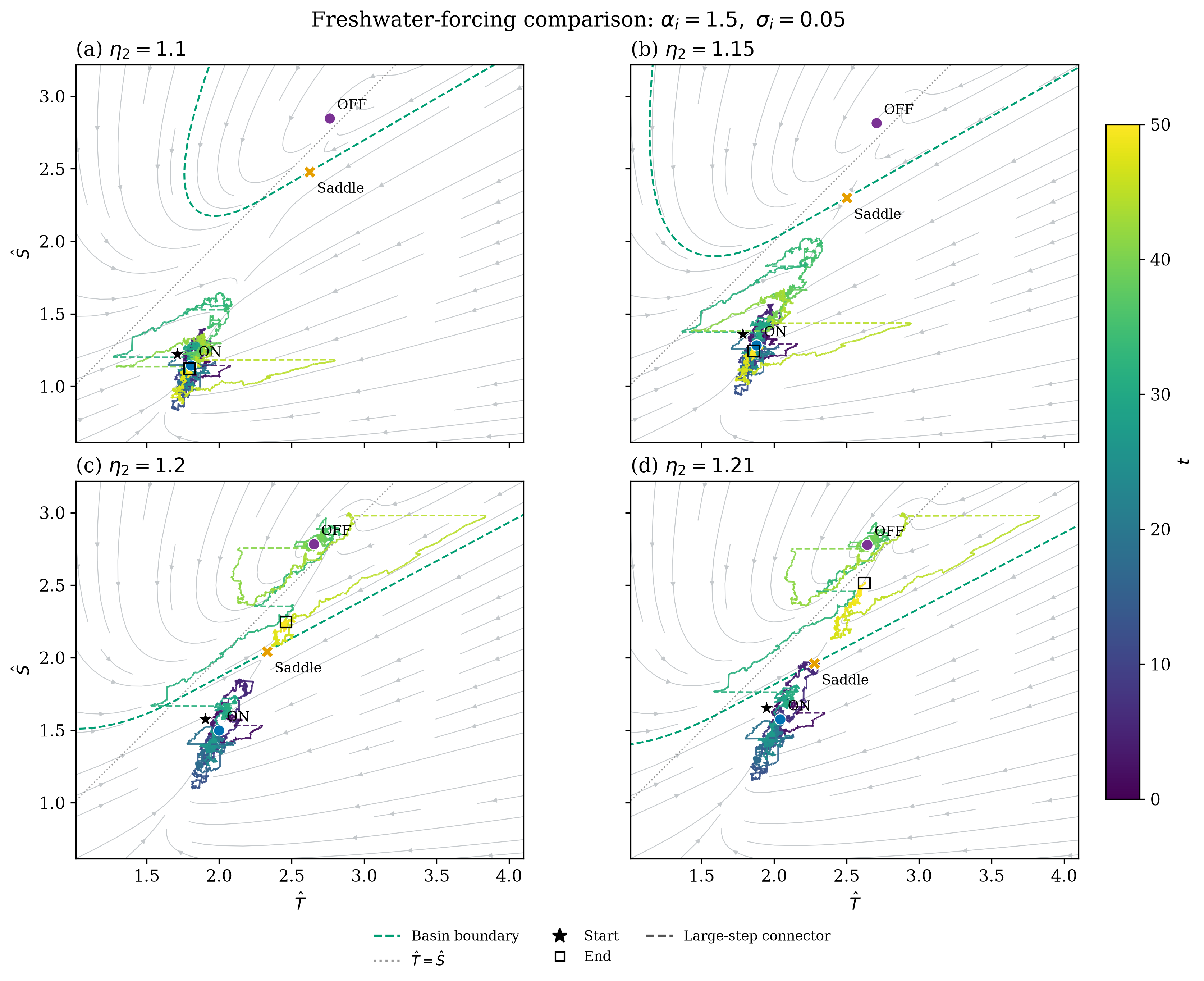}
    \caption{Stochastic trajectories in the temperature--salinity phase plane for different freshwater forcing levels $\eta_2$, superimposed on the corresponding deterministic flow fields and basin boundaries. Trajectory colors indicate time.}
    \label{fig:eta2-phase-comparison}
\end{figure}

Fig.~\ref{fig:eta2-phase-comparison} overlays the stochastic trajectories on the corresponding deterministic flow fields and basin boundaries, with trajectory colors indicating time. As $\eta_2$ increases, the ON equilibrium and the saddle point move closer together, and the stable manifold separating the two basins shifts accordingly. For $\eta_2=1.1$, the ON equilibrium and the saddle point lie at approximately $(1.806,1.144)$ and $(2.623,2.480)$, respectively. At $\eta_2=1.21$, their positions shift to approximately $(2.043,1.575)$ and $(2.277,1.960)$, respectively. As the basin geometry varies across forcing levels, trajectories driven by the same sequence of perturbations follow different paths. In Figs.~\ref{fig:eta2-phase-comparison}(a)--(b), the trajectories fluctuate mainly near the ON equilibrium and return to its vicinity even after large excursions. In Figs.~\ref{fig:eta2-phase-comparison}(c)--(d), the trajectories cross the basin boundary and then approach the OFF equilibrium.

\begin{figure}[!t]
    \centering
    \includegraphics[
        width=\linewidth,
        height=0.60\textheight,
        keepaspectratio
    ]{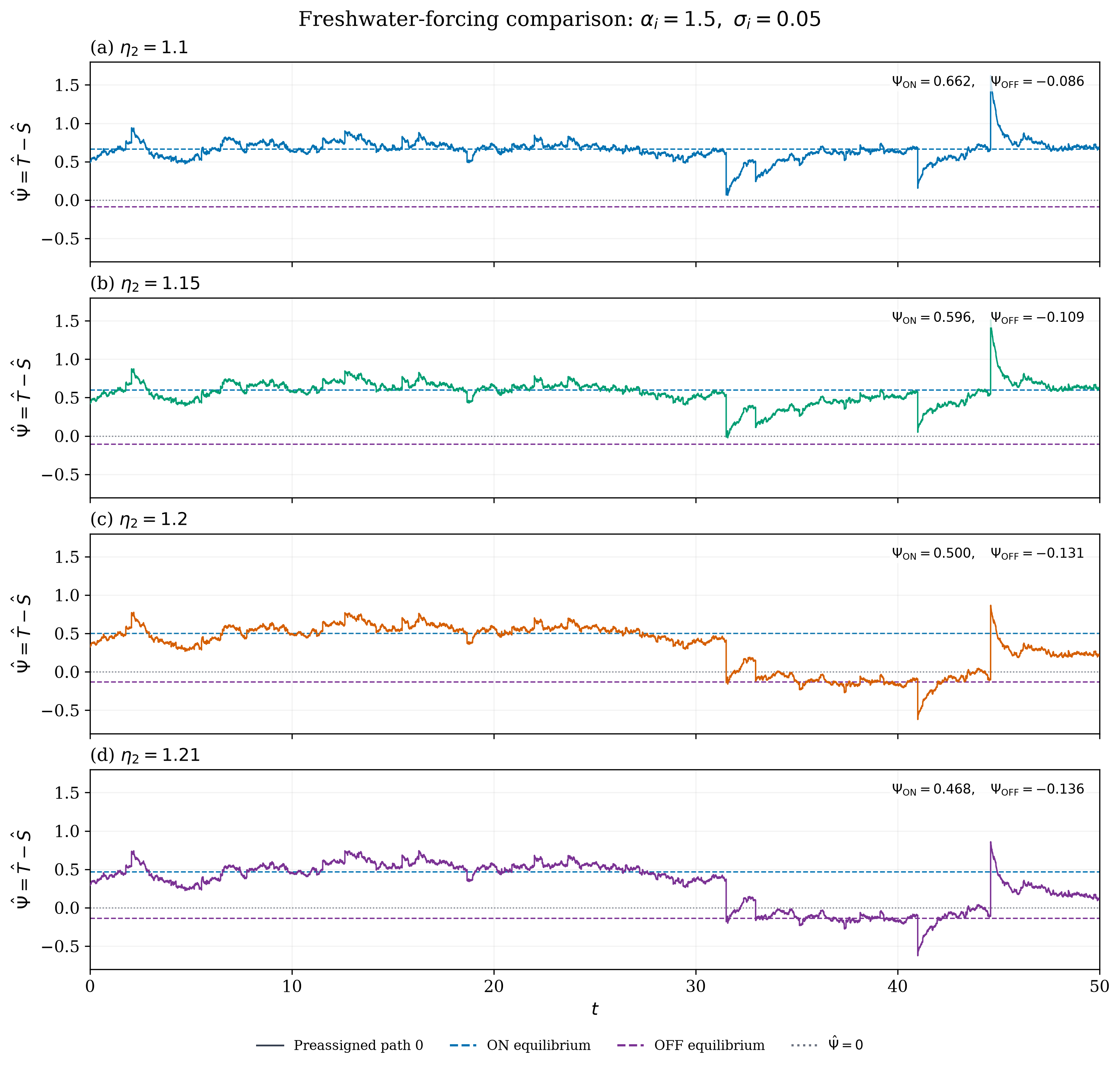}
    \caption{Simple path of  circulation strength $\hat{\Psi}=\hat{T}-\hat{S}$ along the four trajectories shown in Fig.~\ref{fig:eta2-phase-comparison}. All four simulations use the same Gaussian and L\'evy noise increments.}
    \label{fig:eta2-timeseries-comparison}
\end{figure}

Fig.~\ref{fig:eta2-timeseries-comparison} shows how circulation strength varies along the four trajectories. For $\eta_2=1.1, 1.15, 1.2,$ and $1.21$, $\Psi_\mathrm{on}$ are approximately $0.662$, $0.596$, $0.500$, and $0.468$, respectively. Early in the simulations, circulation strength fluctuates around progressively lower values as freshwater forcing increases. Under the same stochastic perturbations, all four trajectories show abrupt changes in the same direction at similar times, but their subsequent evolution differs markedly across forcing levels. After a sharp drop at $t\approx31.5$, circulation strength remains positive for $\eta_2=1.1$ and gradually returns to the vicinity of its ON equilibrium value. For $\eta_2=1.15$, circulation strength falls to near zero, briefly becomes negative, and then recovers toward the forward circulation state. For $\eta_2=1.2$ and $1.21$, the same perturbation produces a drop in circulation strength followed by an adjustment toward the OFF state. After a brief rebound, the two trajectories fluctuate mainly around their respective OFF equilibrium strengths of $-0.131$ and $-0.136$ from approximately $t=33$ to $t=44$. At $t\approx44.6$, all four trajectories exhibit a simultaneous upward jump in circulation strength. Under weaker freshwater forcing, circulation strength subsequently returns to the vicinity of the ON equilibrium value. For $\eta_2=1.2$ and $1.21$, circulation strength becomes positive again but remains below the corresponding ON equilibrium value at $t=50$.

For $\eta_2=1.2$ and $1.21$, the basin crossings in Figs.~\ref{fig:eta2-phase-comparison}(c)--(d), together with the subsequent residence near the OFF equilibrium in Figs.~\ref{fig:eta2-timeseries-comparison}(c)--(d), indicate noise-induced tipping. These observations are consistent with the increased OFF basin occupancy under stronger freshwater forcing reported in Section~\ref{freshwater forcing_1.2}. From a physical perspective, these results suggest that the response of the AMOC to a given environmental perturbation depends on the background freshwater forcing, with stronger freshwater forcing favoring transitions from forward to reverse circulation.


\subsubsection{Effects of the Lévy stability index}

\begin{figure}[!t]
    \centering
    \includegraphics[width=\linewidth, height=0.60\textheight, keepaspectratio]{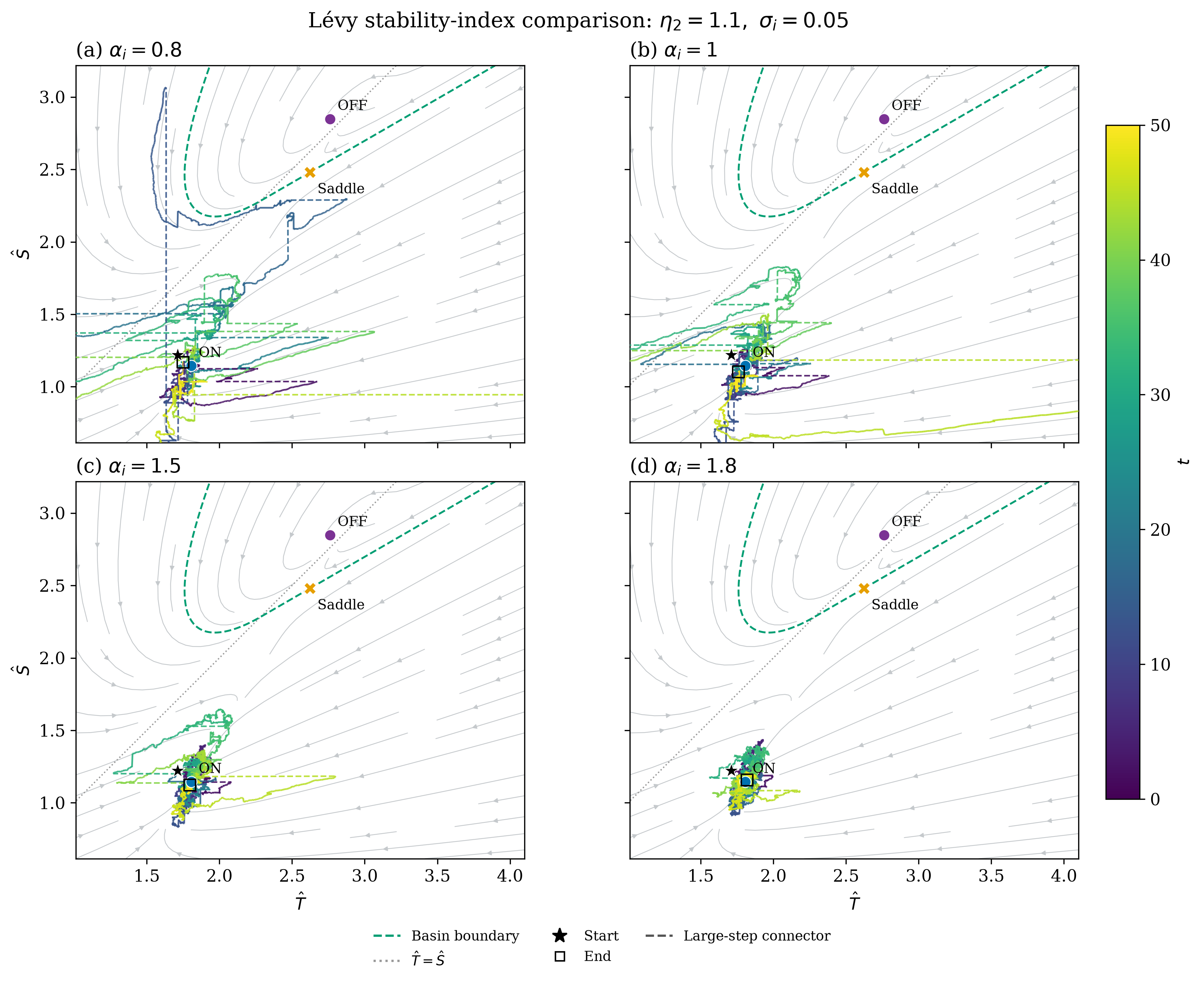}
    \caption{Stochastic trajectories in the temperature--salinity phase plane for $\alpha_i=0.8,1,1.5,1.8$ at fixed freshwater forcing $\eta_2=1.1$ and Lévy noise amplitude $\sigma_i=0.05$.}
    \label{fig:alpha-phase-comparison}
\end{figure}

\begin{figure}[!t]
    \centering
    \includegraphics[width=\linewidth, height=0.60\textheight, keepaspectratio]{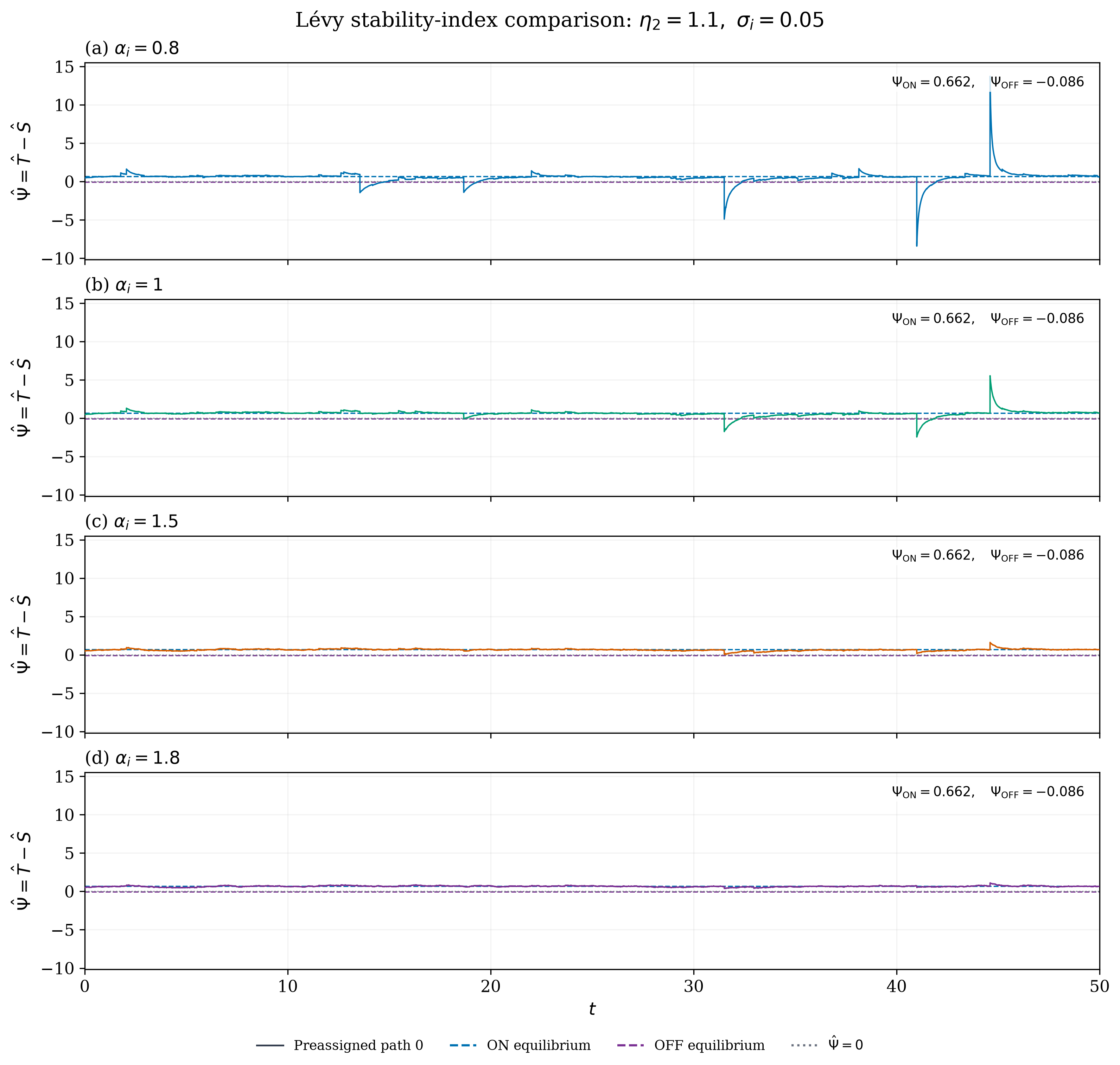}
    \caption{Circulation strength $\hat{\Psi}=\hat{T}-\hat{S}$ along the four trajectories in Fig.~\ref{fig:alpha-phase-comparison}.}
    \label{fig:alpha-timeseries-comparison}
\end{figure}

The joint probability density analysis in Section~\ref{Lévy noise amplitude} indicates that smaller values of the Lévy stability index $\alpha_i$ correspond to broader distributions in the temperature--salinity phase plane. With freshwater forcing fixed, this experiment examines how $\alpha_i$ affects the excursions of trajectories from the ON equilibrium and their subsequent recovery. Figs~\ref{fig:alpha-phase-comparison}--~\ref{fig:alpha-timeseries-comparison} compare trajectories for $\alpha_i=0.8,1,1.5,1.8$, with freshwater forcing fixed at $\eta_2=1.1$ and the Lévy noise amplitude coefficient fixed at $\sigma_i=0.05$. All four trajectories start from the same initial state near the ON equilibrium and share the same Gaussian noise increments. For each value of $\alpha_i$, the simulations use the same underlying random numbers to generate the corresponding Lévy increments.

In Fig.~\ref{fig:alpha-phase-comparison}, the trajectories span a narrower region of the temperature--salinity phase plane as $\alpha_i$ increases. At $\alpha_i=0.8$, the trajectory makes repeated excursions far from $(\hat{T},\hat{S})\approx(1.81,1.14)$. One jump raises the salinity difference $\hat{S}$ to approximately $3.1$. The trajectory then gradually returns to the vicinity of the ON equilibrium. At $\alpha_i=1$, the larger excursions occur mainly along the $\hat{T}$ axis, and the range of $\hat{T}$ is markedly narrower than at $\alpha_i=0.8$. At $\alpha_i=1.5$, the trajectory fluctuates near the ON equilibrium for most of the simulation, with only occasional excursions farther away. At $\alpha_i=1.8$, the trajectory remains most tightly clustered around the ON equilibrium.

In Fig.~\ref{fig:alpha-timeseries-comparison}, the differences among the four circulation strength time series are most pronounced near $t\approx41$ and $t\approx44.6$. At $\alpha_i=0.8$, the first perturbation drives $\hat{\Psi}=\hat{T}-\hat{S}$ down to approximately $-8$, briefly reversing the circulation before $\hat{\Psi}$ returns to positive values. The second perturbation drives $\hat{\Psi}$ above $10$, after which it gradually declines toward the ON equilibrium strength $\Psi_{\mathrm{on}}\approx0.662$. At $\alpha_i=1$, a downward jump and an upward jump occur at similar times, with a minimum of approximately $-2.5$ and a maximum of approximately $5.5$, respectively. At $\alpha_i=1.5$ and $\alpha_i=1.8$, both perturbations produce smaller excursions, and circulation strength remains positive throughout the simulation. The range of fluctuations is narrowest at $\alpha_i=1.8$.

Under baseline freshwater forcing, all four trajectories lie near the ON equilibrium at $t=50$, despite substantial differences in their excursions and recovery paths. The larger excursions observed at smaller $\alpha_i$ are consistent with the broader spatial distributions in the preceding joint probability density analysis. These results suggest that heavier-tailed environmental perturbations can induce more pronounced episodes of both weakening and strengthening of the AMOC.


\subsubsection{Effects of the Lévy noise amplitude}


With freshwater forcing fixed at $\eta_2=1.1$ and the Lévy stability index at $\alpha_i=1.5$, this section examines how jump amplitude affects excursions from the ON equilibrium in temperature--salinity space and the subsequent recovery of circulation strength. The simulations use four amplitude values, $\sigma_i=0,0.025,0.05,0.1$ for $i=1,2,3,4$. All four trajectories start from the same initial state and share the same Gaussian noise increments. Each simulation scales the same sequence of Lévy increments by its respective value of $\sigma_i$. At $\sigma_i=0$, Gaussian noise is the sole source of stochastic forcing.

\begin{figure}[!t]
    \centering
    \includegraphics[width=\linewidth, height=0.60\textheight, keepaspectratio]{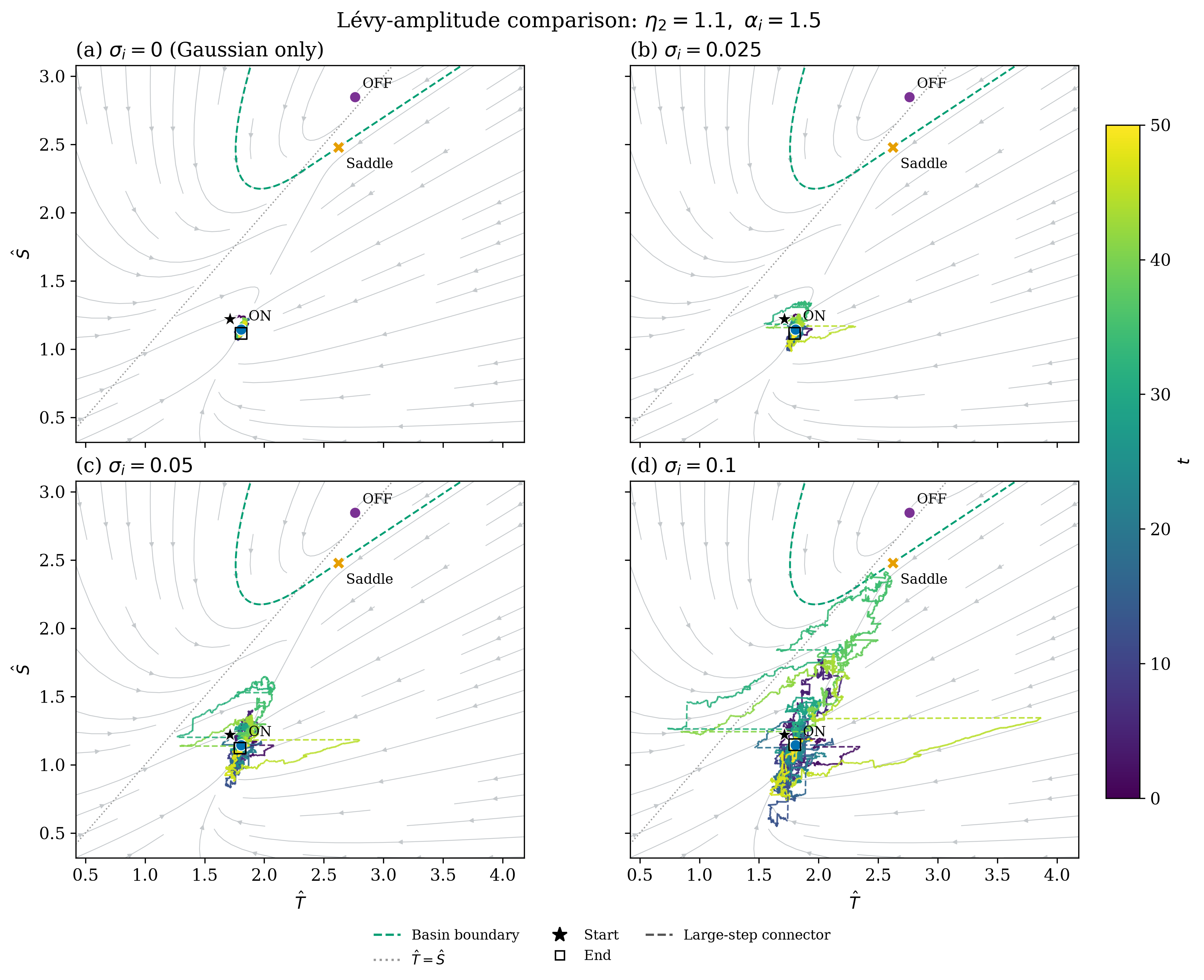}
    \caption{Stochastic trajectories in the temperature--salinity phase plane for four values of the Lévy noise amplitude $\sigma_i$, with freshwater forcing fixed at $\eta_2=1.1$ and the stability index at $\alpha_i=1.5$.}
    \label{fig:sigma-phase-comparison}
\end{figure}

In Fig.~\ref{fig:sigma-phase-comparison}, the trajectories of system~\eqref{eq:mixed-amoc} span a progressively wider region of the temperature--salinity phase plane as $\sigma_i$ increases. At $\sigma_i=0$, the trajectory undergoes a brief initial adjustment and then fluctuates within a narrow range around $(\hat{T},\hat{S})\approx(1.81,1.14)$. At $\sigma_i=0.025$, the trajectory makes a more pronounced excursion along the $\hat{T}$ axis before returning to the vicinity of the ON equilibrium. At $\sigma_i=0.05$, both $\hat{T}$ and $\hat{S}$ vary over wider ranges, and one jump takes the temperature difference to $\hat{T}\approx2.8$. At $\sigma_i=0.1$, the trajectory exhibits larger excursions along both axes and approaches the basin boundary near the saddle point. Despite these differences in excursion size, all four trajectories lie near the ON equilibrium at $t=50$.

\begin{figure}[!t]
    \centering
    \includegraphics[width=\linewidth, height=0.60\textheight, keepaspectratio]{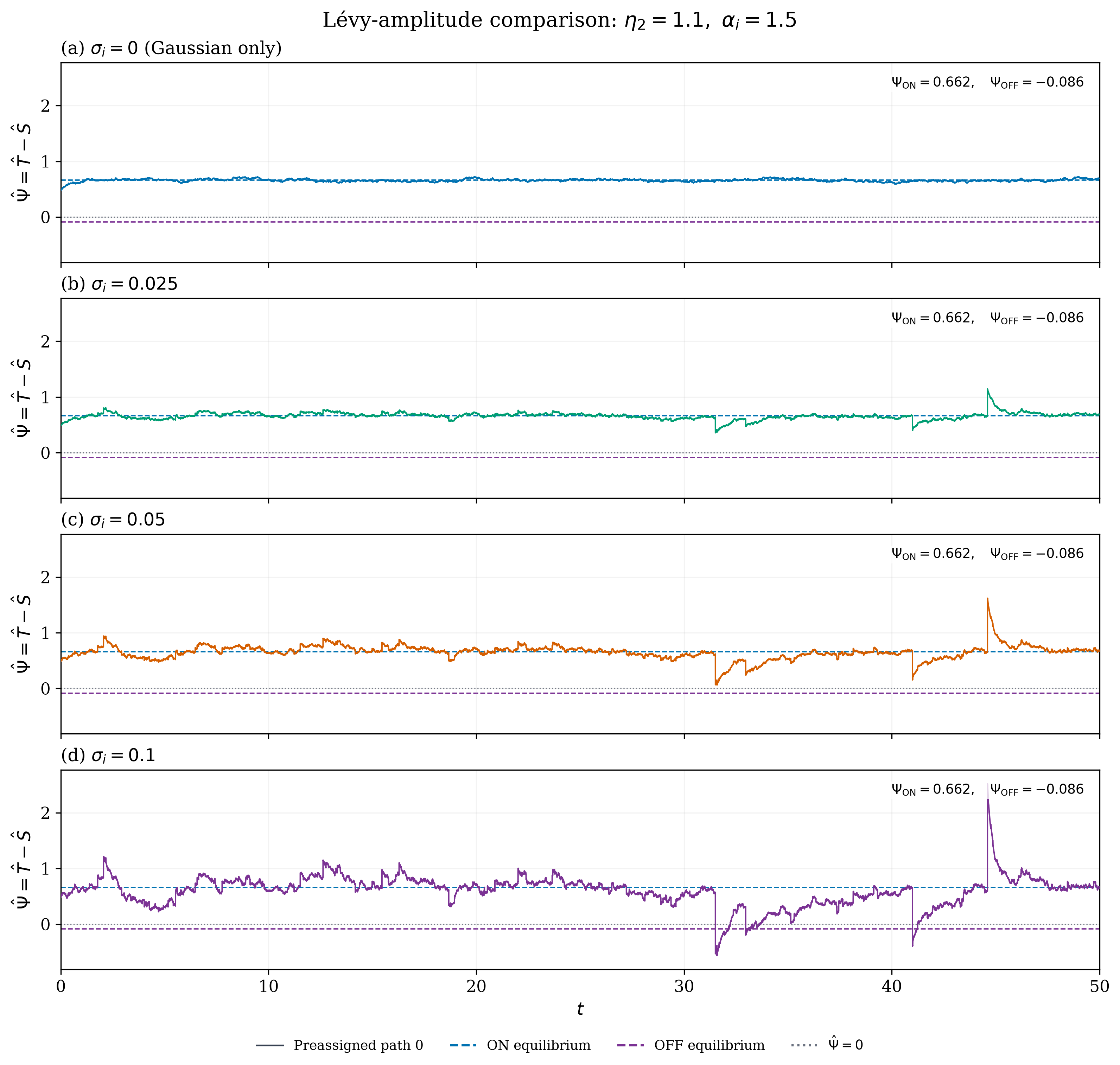}
    \caption{Circulation strength $\hat{\Psi}=\hat{T}-\hat{S}$ along the trajectories in Fig.~\ref{fig:sigma-phase-comparison} for Lévy noise amplitudes $\sigma_i=0,0.025,0.05,0.1$.}
    \label{fig:sigma-timeseries-comparison}
\end{figure}

Fig.~\ref{fig:sigma-timeseries-comparison} illustrates how the excursions in the temperature--salinity plane affect circulation strength. At $\sigma_i=0$, $\hat{\Psi}=\hat{T}-\hat{S}$ fluctuates within a narrow range around the forward circulation equilibrium value $\Psi_{\mathrm{on}}\approx0.662$. In all three simulations with Lévy noise, $\hat{\Psi}$ drops abruptly near $t\approx31.5$ and $t\approx41$, with larger values of $\sigma_i$ producing deeper minima. During the first drop, $\hat{\Psi}$ falls to approximately $0.36$ for $\sigma_i=0.025$ and to just above zero for $\sigma_i=0.05$. For $\sigma_i=0.1$, $\hat{\Psi}$ falls to approximately $-0.55$, and the circulation briefly reverses before forward flow resumes. Increasing $\sigma_i$ also amplifies brief increases in circulation strength. Near $t\approx44.6$, $\hat{\Psi}$ peaks at approximately $1.1$, $1.6$, and $2.5$ for $\sigma_i=0.025$, $0.05$, and $0.1$, respectively, before falling back toward the ON equilibrium value in all three cases.

For a given sequence of L\'evy increments, the magnitude of the circulation response depends on the noise amplitude $\sigma_i$. This dependence is particularly evident near $t\approx31.5$, when the same disturbance causes a moderate weakening of forward circulation at $\sigma_i=0.025$ and a temporary reversal at $\sigma_i=0.1$. In the temperature--salinity phase plane, the increasingly pronounced excursions from the ON equilibrium help explain the broadening of the joint probability density observed in Section~\ref{Lévy noise amplitude}. These findings suggest that, under the same background freshwater forcing, the amplitude of intermittent environmental perturbations plays an important role in determining the extent of AMOC weakening and the subsequent recovery process.

The analysis of stochastic trajectories provides a dynamical interpretation of these statistical patterns. Under baseline freshwater forcing, smaller $\alpha_i$ and larger $\sigma_i$ lead to greater excursions from the ON equilibrium, sometimes accompanied by temporary circulation reversals. The response to the same stochastic perturbations also depends on the background freshwater forcing. While the circulation recovers toward the ON state under weaker forcing, stronger forcing allows trajectories to cross the basin boundary and remain near the OFF equilibrium for extended periods, illustrating noise-induced tipping while the deterministic ON equilibrium remains locally stable.

The numerical results in Section~\ref{sec:numerical-results} suggest that the response of the AMOC to environmental perturbations depends on both the prevailing thermohaline conditions and the statistical characteristics of the perturbations. Increased freshwater input into the high-latitude North Atlantic may weaken forward circulation and reduce its ability to recover from disturbances. Meanwhile, heavier-tailed perturbations, represented by smaller $\alpha_i$, increase the likelihood of extreme fluctuations, while larger noise amplitudes $\sigma_i$ amplify departures from the forward circulation state. These factors jointly influence the persistence of the AMOC and its susceptibility to noise-induced tipping.

\section{Conclusions and future challenges}\label{sec:conclusions}

This study investigates deterministic bifurcations and noise-induced tipping in the Stommel two-box system\eqref{eq:mixed-amoc} subject to Gaussian noise and symmetric $\alpha$-stable L\'evy noise. For $\eta_1=3$ and $\eta_3=0.3$, the deterministic system~\eqref{eq:amoc-nonoise} exhibits bistability over the interval $0.9<\eta_2<1.220115$ (approximately). A nonsmooth bifurcation at $\eta_2=0.9$ gives rise to a stable OFF equilibrium and a saddle point as freshwater forcing increases, while the ON equilibrium remains stable. At $\eta_{2,\mathrm{SN}}\approx1.220115$, the ON equilibrium collides with the saddle point in a smooth saddle-node bifurcation, terminating the forward circulation branch at a positive circulation strength of $\Psi^*\approx0.392$. The separation between these two critical forcing levels accounts for the hysteresis under quasistatic variations in freshwater forcing. Within the bistable regime, the stable manifold of the saddle point delineates the ON and OFF basins of attraction and provides a geometric basis for identifying noise-induced transitions.

The stochastic simulations reveal distinct timescales for local density adjustment and probability redistribution between basins of attraction. In the baseline experiment, the OFF basin occupancy probability continues to increase even after changes in the dominant ON peak slow down. The influence of initial conditions persists throughout the simulation, with approximately $19\%$ of the probability mass remaining in the OFF basin at $t=50$ when the initial distribution favors reverse circulation, about five times the baseline value. Freshwater forcing also plays a crucial role in the persistence of forward circulation. For initial distributions centered at their respective ON equilibria, increasing $\eta_2$ from $1.1$ to $1.2$ raises the OFF basin occupancy probability at $t=50$ from $3.66\%$ to $58.8\%$. Under identical stochastic perturbations, the trajectories recover toward the ON equilibrium at weaker forcing levels but cross the basin boundary and spend extended periods near the OFF equilibrium at stronger forcing levels. Such behavior illustrates noise-induced tipping within the bistable regime. The statistical properties of L\'evy noise further shape the spatial distribution of circulation states. A smaller stability index $\alpha$ produces heavier tails, whereas a larger scale coefficient $\sigma$ amplifies the stochastic increments. Both changes broaden the joint temperature--salinity density at $t=50$. Individual trajectories provide a dynamical explanation for this broadening through larger excursions from the ON equilibrium and the finite time required for subsequent recovery.

The numerical results in Section~\ref{sec:numerical-results} suggest that the response of the AMOC to environmental disturbances depends on the prevailing thermohaline conditions, the amplitude of stochastic forcing, and the likelihood of extreme perturbations. In the North Atlantic, records of freshwater input at high latitudes could help characterize the magnitude and frequency of freshwater anomalies, while observations of meridional temperature and salinity contrasts and overturning transport could reveal how the circulation responds to these disturbances. Tracking the recovery of these quantities after an anomaly subsides may help distinguish transient weakening from a persistent departure from the forward circulation state.

A central challenge for future research is to determine how often a crossing of the basin boundary leads to a sustained transition. Addressing this question will require estimates of first-passage-time distributions from the ON basin to the OFF basin and residence-time distributions near the OFF equilibrium. Another useful measure is the conditional probability that a trajectory reaches a neighborhood of the OFF equilibrium and remains there for a prescribed duration following entry into the OFF basin. Comparing these quantities across different freshwater forcing levels, stability indices, and noise amplitudes would help identify conditions that favor sustained tipping. Extending the analysis to more comprehensive ocean models with time-dependent freshwater forcing would also offer further insight into how changes in the North Atlantic background state affect circulation transitions and recovery.

\renewcommand{\theequation}{\thesection.\arabic{equation}}
\setcounter{equation}{0}

\renewcommand{\theequation}{\thesection.\arabic{equation}}
\setcounter{equation}{0}
\bigskip
\noindent\textbf{Data availability}

The numerical algorithms and source code that support the findings of this study are available from the corresponding author upon reasonable request.

\bigskip
\noindent\textbf{Declaration of competing interest}

No author associated with this paper has disclosed any potential or pertinent conflicts which
may be perceived to have impending conflict with this work.

\bigskip
\noindent\textbf{Acknowledgments}

This work is dedicated to Professor Jinqiao Duan on the occasion of his 65th birthday. This work was supported by the Guangdong Basic and Applied Basic Research Foundation (Grant No. 2025A1515012560), the Guangdong Introduction Program (Grant No. 2023QN10X753) and National
Foreign Experts Program (Grant No. 111001819820258003).


\end{document}